\documentclass[11pt]{article}

\usepackage[english]{babel}
\usepackage[letterpaper,top=2cm,bottom=2cm,left=3cm,right=3cm,marginparwidth=1.75cm]{geometry}

\usepackage{amsmath}
\usepackage{amssymb}
\usepackage{amsthm}

\usepackage{graphicx}
\usepackage{booktabs}
\usepackage{caption}
\usepackage{subcaption}
\usepackage{xcolor}
\usepackage[utf8]{inputenc}
\usepackage{tikz}
\usetikzlibrary{calc,graphs,graphs.standard,quotes,decorations.pathreplacing,arrows.meta,positioning,decorations.markings}
\usepackage{enumerate}
\usepackage{float}

\usepackage[colorlinks=true,linkcolor=black,citecolor=black,urlcolor=black]{hyperref}
\usepackage{doi}
\usepackage{textcomp}

\newtheorem{theorem}{Theorem}
\newtheorem{lemma}[theorem]{Lemma}
\newtheorem{corollary}[theorem]{Corollary}
\newtheorem{conjecture}[theorem]{Conjecture}
\newtheorem{remark}[theorem]{Remark}

\newtheorem{proposition}[theorem]{Proposition}

\newtheorem{example}[theorem]{Example}

\title{\large\textbf{TRINAJSTI\'C INDICES OF TREES: COUNTEREXAMPLES TO WANG ET AL.'S THEOREM,
A NEW PROOF OF FURTULA'S CONJECTURE, AND CRITICAL EXPONENTS}
\thanks{This manuscript was originally submitted to \textit{MATCH Communications in Mathematical and in Computer Chemistry} on December 15, 2026.}}

\author{%
D. Pacheco\textsuperscript{a}
\qquad V. S. Ponciano\textsuperscript{b,c}
\qquad S. Dantas\textsuperscript{b}\\
\\
{\small \textsuperscript{a} State University of North Fluminense, RJ, Brazil.}\\
{\small \textsuperscript{b} Fluminense Federal University, RJ, Brazil.}\\
{\small \textsuperscript{c} State University of Rio de Janeiro, RJ, Brazil.}\\
{\small \textit{E-mails:} diego.pacheco@uenf.br; vitor\_ponciano@id.uff.br; sdantas@id.uff.br}
}

\date{\today}

\begin{document}

\maketitle

\begin{abstract}
Furtula conjectured that the star minimizes the Trinajsti\'c index among trees of order $n\geq11$. Wang et al. subsequently presented a proof relying on a claimed monotonicity property of a pendent-vertex transformation. We construct two infinite families of counterexamples to this property, each covering every order $n\geq10$. Using an independent approach based on centroid decompositions and structural reductions within rooted branches, we prove Furtula's conjecture and establish that the star uniquely attains the minimum $(n-1)(n-2)^2$ for $n\geq11$. Exhaustive enumeration completes the characterization of the minimizers for $3\leq n\leq10$ and establishes the sharpness of this threshold. We further extend the extremal result to the general Trinajsti\'c index for every $0<\alpha\leq2$ and $n\geq11$. 
Finally, for each $n\geq4$, we establish the existence of a unique critical exponent $\alpha_n$ determining whether the star minimizes the general Trinajsti\'c index. In particular, $\alpha_4=1$, $1<\alpha_n<2$ for $5\leq n\leq10$, and $\alpha_n>2$ for $n\geq11$. Furthermore, we establish the asymptotic upper bound $\limsup_{n\to\infty}\alpha_n/\sqrt{\log_2 n}\leq1$.
\end{abstract}

\section{Introduction}
\label{sec:introduction}

In chemical graph theory, molecular structures are represented by graphs whose vertices and edges correspond to atoms and chemical bonds, respectively \cite{Gutman1986,Nenad1992}. Topological indices provide numerical descriptors of molecular structure and are widely used in the investigation of relationships between molecular structure and physical, chemical, and biological properties \cite{Todeschini2009}. The study of such descriptors dates back to the seminal work of Wiener \cite{Wiener1947}, who introduced the \textit{path number} to investigate the boiling points of paraffins. Among distance-based topological indices, those measuring structural imbalance are particularly relevant to the study of how vertices differ in their relative distances to the remaining vertices of a graph.

Let $G=(V,E)$ be a simple connected undirected graph of order $n=|V(G)|$ and size $m=|E(G)|$. Write $d(v)$ for the degree of a vertex $v$ and $d(u,v)$ for the distance between vertices $u$ and $v$, that is, the length of a shortest $u$--$v$ path. A vertex of degree one is called pendent. Let $\mathcal{T}(n)$ denote the family of trees of order $n$, and let $P_n$ and $S_n$ denote the path and the star of order $n$, respectively. For distinct vertices $u,v\in V(G)$, define
\[
\begin{aligned}
n(u)&=\left|\left\{w\in V(G):d(w,u)<d(w,v)\right\}\right|, \\
n(v)&=\left|\left\{w\in V(G):d(w,v)<d(w,u)\right\}\right|.
\end{aligned}
\]
These quantities depend on the pair $\{u,v\}$, and vertices equidistant from $u$ and $v$ contribute to neither count. We write $\eta_G(u,v)=n(u)-n(v)$.

Furtula \cite{Furtula2022} introduced the Trinajsti\'c index as
\begin{equation}
\label{eq:trinajstic}
NT(G)=\sum_{\{u,v\}\in\binom{V(G)}{2}}(n(u)-n(v))^2,
\end{equation}
where $\binom{V(G)}{2}$ denotes the set of all unordered pairs of distinct vertices of $G$. Unlike indices defined only over adjacent vertex pairs, the Trinajsti\'c index accounts for distance imbalance between both adjacent and nonadjacent vertices.

Wang et al. \cite{Wang2022} subsequently introduced the general Trinajsti\'c index, defined for $\alpha>0$ by
\begin{equation}
NT_{\alpha}(G)=\sum_{\{u,v\}\in\binom{V(G)}{2}}|n(u)-n(v)|^{\alpha}.
\end{equation}
They obtained explicit formulas for double stars, double brooms, Kragujevac trees, firefly graphs, and wheel graphs. In particular, $NT_2=NT$, whereas $NT_1$ coincides with the total Mostar index, also known as the distance-unbalancedness introduced by Miklavi\v{c} and \v{S}parl \cite{MiklavicSparl2021}.

An extremal result closely related to the problem considered here was established by Kramer and Rautenbach \cite{KramerRautenbach2021}, who proved that every tree $T$ of order $n$ satisfies
\(NT_1(T)\geq(n-1)(n-2),\)
with equality if and only if $T\cong S_n$ or $T\cong P_4$. Their proof relies on lower bounds obtained by considering only vertex pairs at distance one or two. This result provides a natural connection between the minimization problems for the cases $\alpha=1$ and $\alpha=2$ of the general Trinajsti\'c index.

For the Trinajsti\'c index itself, Furtula \cite{Furtula2022} formulated three conjectures concerning extremal graphs. Tang \cite{Tang2023} disproved two of these conjectures, concerning a necessary condition for a connected graph to have zero Trinajsti\'c index and the characterization of connected graphs attaining the maximum index at a fixed order. Furthermore, Tang established that the maximum Trinajsti\'c index among connected graphs of order $n$ is asymptotically equal to $(1/2-o(1))n^4$.

Based on computational investigations of trees of orders ranging from $6$ to $20$, Furtula \cite{Furtula2022} proposed the following conjecture.

\begin{conjecture}[\cite{Furtula2022}, Conjecture 3.1]
\label{conj:furtula}
Among all trees of order $n\geq11$, the star $S_n$ attains the minimum Trinajsti\'c index.
\end{conjecture}

Wang et al. \cite{Wang2024} presented a proof of Conjecture~\ref{conj:furtula} based on a pendent-vertex transformation. Specifically, their Theorem 2.1 asserts that transferring a nonempty set of pendent neighbors of a vertex to an adjacent vertex of a non-star tree of order $n\geq10$ strictly decreases its Trinajsti\'c index. However, this monotonicity property does not hold in general. We construct two infinite families of counterexamples, each covering every order $n\geq10$. The first involves the transfer of a single pendent vertex, whereas the second involves the transfer of all pendent neighbors of a vertex to its unique non-pendent neighbor. Since the proof of Conjecture~\ref{conj:furtula} in \cite{Wang2024} relies directly on their Theorem 2.1, these counterexamples invalidate the argument as presented.

To establish Furtula's conjecture, we develop an independent approach based on rooting a tree at a centroid and deriving lower bounds for selected pair contributions within its branches. The essential distinction from the approach of Wang et al. \cite{Wang2024} is that our structural reductions act on selected contributions rather than on the entire Trinajsti\'c index, thereby avoiding the need for a global monotonicity property. By combining these reductions with algebraic inequalities and a detailed analysis of exceptional branch configurations, we establish the following result.

\begin{theorem}
\label{thm:main_result}
Let $T\in\mathcal{T}(n)$, where $n\geq11$. Then
\[
NT(T)\geq(n-1)(n-2)^2,
\]
with equality if and only if $T$ is isomorphic to the star $S_n$.
\end{theorem}

In addition, we establish the sharpness of the threshold $n\geq11$ and complete the characterization of the minimizers for all orders $n\geq3$. For $3\leq n\leq10$, exhaustive enumeration yields the exact minimum values and verifies the uniqueness of the minimizers up to isomorphism. These computational results also independently confirm the minimizing trees of orders $6\leq n\leq10$ depicted by Furtula \cite[Figure~4]{Furtula2022}.

We also investigate the extremal behavior of the general Trinajsti\'c index. We prove that the star uniquely minimizes this index for every $n\geq11$ and $0<\alpha\leq2$. More generally, for each order $n\geq4$, 
we establish the existence of a unique critical exponent $\alpha_n$ separating the regime in which the star is a minimizer from that in which it is not. 
By considering balanced double brooms, we further establish that $\limsup_{n\to\infty}\alpha_n/\sqrt{\log_2 n}\leq1$. These results connect the extremal problem for distance-unbalancedness studied by Kramer and Rautenbach \cite{KramerRautenbach2021} with Furtula's conjecture and extend the investigation to a broader family of distance-based topological indices.

The results also have implications for chemical trees, conventionally defined as trees of maximum degree at most four. Since $S_n$ is not a chemical tree for $n\geq6$, our extremal results imply that every chemical tree $T$ of order $n\geq11$ satisfies $NT_\alpha(T)>(n-1)(n-2)^\alpha$ for every $0<\alpha\leq2$. These bounds provide a reference for the corresponding minimization problems restricted to chemical trees.

The remainder of this paper is organized as follows. Section~\ref{sec:preliminaries} introduces the notation, definitions, and auxiliary results. Section~\ref{sec:main_results} presents two infinite families of counterexamples to Theorem~2.1 of Wang et al. \cite{Wang2024}, establishes Furtula's conjecture through an independent proof, and completes the characterization of the minimizing trees for small orders. It also extends the extremal result to the general Trinajsti\'c index, establishes the existence of critical exponents for star minimization, and derives an asymptotic upper bound for these exponents. Finally, Section~\ref{sec:conclusion} summarizes the main results.

\section{Preliminaries}
\label{sec:preliminaries}

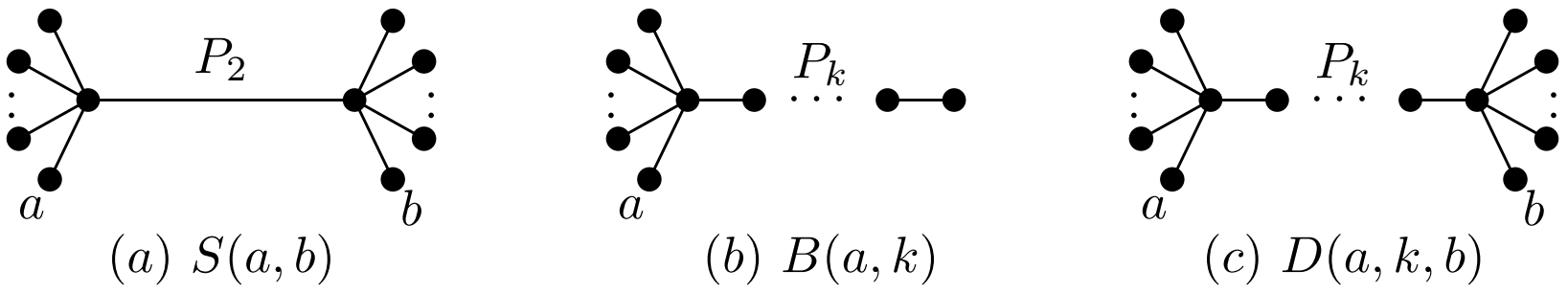
\begin{figure}[!h]
\centering
\begin{tikzpicture}[
    x=0.46cm,y=0.55cm,
    edge/.style={draw=black,line width=.55pt},
    vertex/.style={circle,draw=black,fill=black,
                   inner sep=1.5pt},
    font=\small
]


\begin{scope}
    \draw[edge] (0,0)--(4,0);

    \foreach \t in {120,155,205,240}
        \draw[edge] (0,0)--++(\t:1.15)
        node[vertex]{};

    \foreach \t in {-60,-25,25,60}
        \draw[edge] (4,0)--++(\t:1.15)
        node[vertex]{};

    \node at (-1.15,0) {$\vdots$};
    \node at (5.15,0) {$\vdots$};

    \node[vertex] at (0,0){};
    \node[vertex] at (4,0){};

    \node[above] at (2,0) {$P_2$};
    \node at (-.85,-1.35) {$a$};
    \node at (4.85,-1.35) {$b$};

    \node at (2,-2.0) {$(a)\ S(a,b)$};
\end{scope}


\begin{scope}[shift={(9.0,0)}]

    \foreach \t in {120,155,205,240}
        \draw[edge] (0,0)--++(\t:1.15)
        node[vertex]{};

    \node at (-1.15,0) {$\vdots$};

    \draw[edge] (0,0)--(1,0);
    \draw[edge] (3,0)--(4,0);
    \node at (2,0) {$\cdots$};

    \foreach \x in {0,1,3,4}
        \node[vertex] at (\x,0){};

    \node at (2,.45) {$P_k$};
    \node at (-.85,-1.35) {$a$};

    \node at (2,-2.0) {$(b)\ B(a,k)$};
\end{scope}


\begin{scope}[shift={(16.85,0)}]

    \foreach \t in {120,155,205,240}
        \draw[edge] (0,0)--++(\t:1.15)
        node[vertex]{};

    \foreach \t in {-60,-25,25,60}
        \draw[edge] (4,0)--++(\t:1.15)
        node[vertex]{};

    \node at (-1.15,0) {$\vdots$};
    \node at (5.15,0) {$\vdots$};

    \draw[edge] (0,0)--(1,0);
    \draw[edge] (3,0)--(4,0);
    \node at (2,0) {$\cdots$};

    \foreach \x in {0,1,3,4}
        \node[vertex] at (\x,0){};

    \node at (2,.45) {$P_k$};
    \node at (-.85,-1.35) {$a$};
    \node at (4.85,-1.35) {$b$};

    \node at (2,-2.0) {$(c)\ D(a,k,b)$};
\end{scope}

\end{tikzpicture}
\caption{Illustrations of the tree families:
(a) double star $S(a,b)$;
(b) broom $B(a,k)$;
and (c) double broom $D(a,k,b)$.}
\label{fig:tree_families}
\end{figure}

For integers $a,b\geq0$ and $k\geq2$, let $D(a,k,b)$ denote the double broom obtained by attaching $a$ and $b$ pendent vertices to the respective endpoints of $P_k$ \cite{Wang2022}. Its order is $a+k+b$. The double star $S(a,b)\cong D(a,2,b)$ and the broom $B(a,k)\cong D(a,k,0)$ have orders $a+b+2$ and $a+k$, respectively. Also, $D(0,k,0)\cong P_k$ and $S(a,0)\cong S_{a+2}$. Figure~\ref{fig:tree_families} illustrates the three families.

By Theorem 3.1 of Wang et al. \cite{Wang2022}, taking $\alpha=2$, we obtain
\begin{equation}
\label{eq:double_star}
NT(S(a,b))=(a+b)^3+ab(a+b)+(ab+1)(a-b)^2.
\end{equation}

For distinct vertices $u,v$ of a tree $T$, let $P_{uv}$ be their unique connecting path. Its midpoint determines the contribution of $\{u,v\}$ to the index.

\begin{lemma}
\label{lem:distance_decomposition}
Let $T$ be a tree and let $u,v\in V(T)$ be distinct vertices.

\begin{enumerate}
\item[(i)] If $d(u,v)$ is odd, let $e$ be the middle edge of $P_{uv}$, and let $C_u$ and $C_v$ be the components of $T-e$ containing $u$ and $v$, respectively. Then
\[
n(u)=|V(C_u)|,\qquad n(v)=|V(C_v)|.
\]
Moreover, no vertex of $T$ is equidistant from $u$ and $v$.

\item[(ii)] If $d(u,v)$ is even, let $w$ be the middle vertex of $P_{uv}$, and let $C_u$ and $C_v$ be the components of $T-w$ containing $u$ and $v$, respectively. Then
\[
n(u)=|V(C_u)|,\qquad n(v)=|V(C_v)|.
\]
The vertices equidistant from $u$ and $v$ are precisely those in $V(T)\setminus(V(C_u)\cup V(C_v))$.
\end{enumerate}
\end{lemma}

\begin{proof}
For each vertex $x\in V(T)$, let $p$ be the unique vertex of $P_{uv}$ closest to $x$. Since $T$ is a tree, both paths from $x$ to $u$ and from $x$ to $v$ pass through $p$. Consequently,
\[
d(x,u)-d(x,v)=d(p,u)-d(p,v).
\]
Thus, the comparison between $d(x,u)$ and $d(x,v)$ depends only on the position of $p$ relative to the midpoint of $P_{uv}$.

If $d(u,v)$ is odd, then $d(p,u)<d(p,v)$ if and only if $x\in V(C_u)$, whereas $d(p,v)<d(p,u)$ if and only if $x\in V(C_v)$. Since $V(C_u)$ and $V(C_v)$ partition $V(T)$, statement (i) follows.

If $d(u,v)$ is even, the same strict inequalities hold precisely for the vertices in $V(C_u)$ and $V(C_v)$, respectively. For every remaining vertex $x$, we have $p=w$ and hence $d(x,u)=d(x,v)$. This proves statement (ii).
\end{proof}

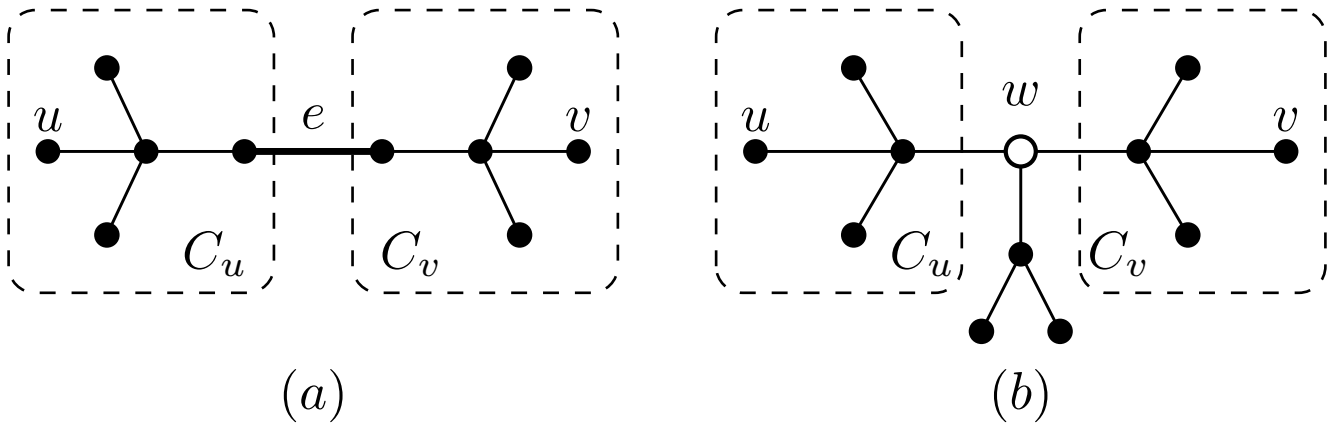
\begin{figure}[!h]
\centering
\begin{tikzpicture}[
    x=0.65cm,y=0.85cm,
    edge/.style={draw=black,line width=.55pt},
    vertex/.style={circle,draw=black,fill=black,
                   inner sep=1.5pt},
    middle/.style={circle,draw=black,fill=white,
                   inner sep=2pt,line width=.8pt},
    component/.style={draw=black,dashed,
                      rounded corners=5pt,
                      line width=.5pt},
    font=\small
]


\begin{scope}

    \draw[component] (-.4,-1.1) rectangle (2.3,1.1);
    \draw[component] (3.1,-1.1) rectangle (5.8,1.1);

    \draw[edge] (0,0)--(2,0);
    \draw[edge] (3.4,0)--(5.4,0);

    \draw[black,line width=1.3pt]
        (2,0)--(3.4,0)
        node[midway,above] {$e$};

    \foreach \x in {0,1,2,3.4,4.4,5.4}
        \node[vertex] at (\x,0){};

    \draw[edge] (1,0)--(.6,.65) node[vertex]{};
    \draw[edge] (1,0)--(.6,-.65) node[vertex]{};

    \draw[edge] (4.4,0)--(4.8,.65) node[vertex]{};
    \draw[edge] (4.4,0)--(4.8,-.65) node[vertex]{};

    \node[above] at (0,0) {$u$};
    \node[above] at (5.4,0) {$v$};

    \node at (1.7,-.8) {$C_u$};
    \node at (3.7,-.8) {$C_v$};

    \node at (2.7,-1.9) {$(a)$};

\end{scope}


\begin{scope}[shift={(7.2,0)}]

    \draw[component] (-.4,-1.1) rectangle (2.1,1.1);
    \draw[component] (3.3,-1.1) rectangle (5.8,1.1);

    \draw[edge] (0,0)--(5.4,0);

    \foreach \x in {0,1.5,3.9,5.4}
        \node[vertex] at (\x,0){};

    \draw[edge] (1.5,0)--(1,.65) node[vertex]{};
    \draw[edge] (1.5,0)--(1,-.65) node[vertex]{};

    \draw[edge] (3.9,0)--(4.4,.65) node[vertex]{};
    \draw[edge] (3.9,0)--(4.4,-.65) node[vertex]{};

    \draw[edge] (2.7,0)--(2.7,-.8);
    \draw[edge] (2.7,-.8)--(2.3,-1.4)
        node[vertex]{};
    \draw[edge] (2.7,-.8)--(3.1,-1.4)
        node[vertex]{};

    \node[vertex] at (2.7,-.8){};
    \node[middle] at (2.7,0){};

    \node[above] at (0,0) {$u$};
    \node[above] at (5.4,0) {$v$};
    \node[above] at (2.7,0.2) {$w$};

    \node at (1.7,-.8) {$C_u$};
    \node at (3.7,-.8) {$C_v$};

    \node at (2.7,-1.9) {$(b)$};

\end{scope}

\end{tikzpicture}
\caption{Components associated with the midpoint
of the unique $u$--$v$ path in a tree:
(a) odd distance, with middle edge $e$;
and (b) even distance, with middle vertex $w$.
Dashed contours indicate the components
$C_u$ and $C_v$.}
\label{fig:distance_decomposition}
\end{figure}

Figure~\ref{fig:distance_decomposition} illustrates both cases.

By Lemma~\ref{lem:distance_decomposition}, $\eta_T(u,v)=|V(C_u)|-|V(C_v)|$, where $C_u$ and $C_v$ are the corresponding components.
If $u$ is a pendent vertex adjacent to $v$, then $n(u)=1$ and $n(v)=n-1$. Thus every pendent edge contributes $W=(n-2)^2$ to the index.

In $S_n$, only the $n-1$ pendent edges contribute, since any two leaves have equal counts. Hence
\begin{equation}
\label{eq:star_index}
NT(S_n)=(n-1)W=(n-1)(n-2)^2.
\end{equation}

\begin{example}
Let $P_6=v_1v_2\cdots v_6$ be the path of order six, with its vertices labeled consecutively along the path. By Lemma~\ref{lem:distance_decomposition}, $\eta_{P_6}(v_i,v_j)=i+j-7$ for $1\leq i<j\leq6$. For the nonadjacent pair $\{v_1,v_3\}$, the vertex $v_2$ is equidistant from both vertices. Thus $n(v_1)=1$ and $n(v_3)=4$, giving a contribution of $(1-4)^2=9$. Summing over all $15$ unordered pairs gives
\[
NT(P_6)=2\cdot16+2\cdot9+4\cdot4+4\cdot1=70.
\]
By Equation~\eqref{eq:star_index}, $NT(S_6)=5\cdot16=80$, so $NT(P_6)<NT(S_6)$.
\end{example}

A vertex $c$ of a tree $T$ of order $n$ is a centroid if every component of $T-c$ has order at most $n/2$ \cite{SzekelyWang2005,DurantWagner2019}. Equivalently, $c$ minimizes the sum of distances to all vertices of $T$ \cite{DurantWagner2019}.

\begin{lemma}
\label{lem:centroid}
Every tree $T$ of order $n$ has a vertex $c$ such that every component of $T-c$ has order at most $n/2$.
\end{lemma}

\begin{proof}
Let $c$ be a vertex minimizing
\[
D_T(v)=\sum_{x\in V(T)}d(v,x).
\]
Suppose that a component $R$ of $T-c$ has order $s>n/2$, and let $r$ be the unique neighbor of $c$ belonging to $R$. Moving from $c$ to $r$ decreases the distance to each of the $s$ vertices in $R$ by one and increases the distance to each of the remaining $n-s$ vertices by one. Hence, $D_T(r)-D_T(c)=n-2s<0$, contradicting the choice of $c$.
\end{proof}

Root $T$ at a centroid $c$. The $d=d(c)$ components $R_i$ of $T-c$ are called branches at $c$. Each $R_i$ is rooted at the unique neighbor $r_i$ of $c$ in $R_i$. With $b_i=|V(R_i)|$,
\begin{equation}
\label{eq:branch_orders}
\sum_{i=1}^{d}b_i=n-1,
\quad
1\leq b_i\leq\left\lfloor\frac{n}{2}\right\rfloor.
\end{equation}

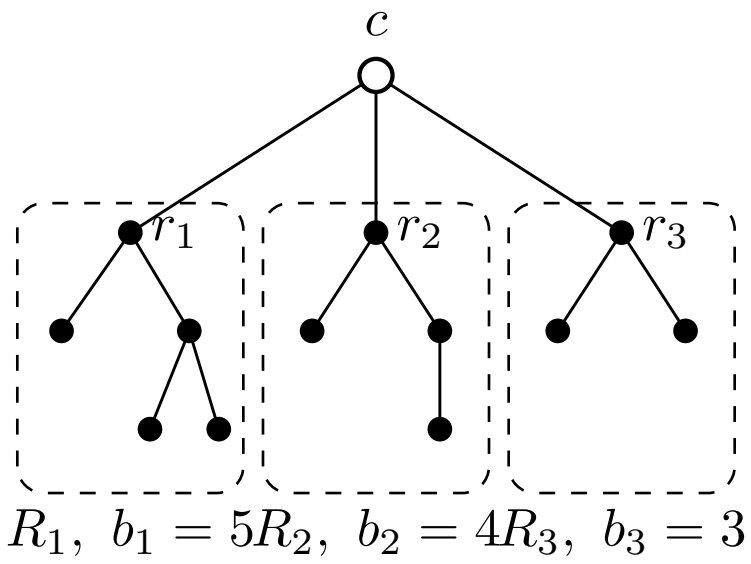
\begin{figure}[!h]
\centering
\begin{tikzpicture}[
    x=0.65cm,y=0.65cm,
    edge/.style={draw=black,line width=.55pt},
    vertex/.style={circle,draw=black,fill=black,
                   inner sep=1.5pt},
    centroid/.style={circle,draw=black,fill=white,
                     inner sep=2.2pt,line width=.8pt},
    branch/.style={draw=black,dashed,
                   rounded corners=5pt,
                   line width=.5pt},
    font=\small
]


\draw[branch] (-3.65,-3.65) rectangle (-1.35,-.7);
\draw[branch] (-1.15,-3.65) rectangle (1.15,-.7);
\draw[branch] (1.35,-3.65) rectangle (3.65,-.7);


\draw[edge] (0,.6)--(-2.5,-1);
\draw[edge] (0,.6)--(0,-1);
\draw[edge] (0,.6)--(2.5,-1);


\draw[edge] (-2.5,-1)--(-3.2,-2);
\draw[edge] (-2.5,-1)--(-1.9,-2);
\draw[edge] (-1.9,-2)--(-2.3,-3);
\draw[edge] (-1.9,-2)--(-1.6,-3);

\foreach \x/\y in {
    -2.5/-1,-3.2/-2,-1.9/-2,-2.3/-3,-1.6/-3}
    \node[vertex] at (\x,\y){};

\node[right] at (-2.5,-1) {$r_1$};
\node at (-2.5,-4.05) {$R_1,\ b_1=5$};


\draw[edge] (0,-1)--(-.65,-2);
\draw[edge] (0,-1)--(.65,-2);
\draw[edge] (.65,-2)--(.65,-3);

\foreach \x/\y in {0/-1,-.65/-2,.65/-2,.65/-3}
    \node[vertex] at (\x,\y){};

\node[right] at (0,-1) {$r_2$};
\node at (0,-4.05) {$R_2,\ b_2=4$};


\draw[edge] (2.5,-1)--(1.85,-2);
\draw[edge] (2.5,-1)--(3.15,-2);

\foreach \x/\y in {2.5/-1,1.85/-2,3.15/-2}
    \node[vertex] at (\x,\y){};

\node[right] at (2.5,-1) {$r_3$};
\node at (2.5,-4.05) {$R_3,\ b_3=3$};


\node[centroid] at (0,.6){};
\node[above] at (0,.8) {$c$};

\end{tikzpicture}
\caption{A tree of order $n=13$ rooted at
a centroid $c$, with three branches
$R_1$, $R_2$, and $R_3$ of orders
$5$, $4$, and $3$, respectively.
The open circle denotes the centroid,
and the dashed contours indicate the branches.}
\label{fig:centroid_branches}
\end{figure}

For $n\geq3$ we have $d(c)\geq2$, since $n-1>n/2$. Figure~\ref{fig:centroid_branches} shows a tree of order $13$ with branch orders $5$, $4$, and $3$.

The parent of $v\neq c$ is its neighbor on the path to $c$. All other neighbors are children; the children of $c$ are all its neighbors. A vertex without children is a leaf. The descendants of $v$ are the vertices $x\neq v$ whose paths to $c$ contain $v$. Together with $v$ they induce the rooted subtree $T_v$ \cite{SzekelyWang2005}. For $v\neq c$, $T_v$ lies in a branch, so
\begin{equation}
\label{eq:subtree_order}
1\leq |V(T_v)|\leq
\left\lfloor\frac{n}{2}\right\rfloor.
\end{equation}
Moreover, if $u$ is a child of $v$, then $T_u$ is a proper subtree of $T_v$, and hence
\begin{equation}
\label{eq:subtree_monotonicity}
|V(T_u)|<|V(T_v)|.
\end{equation}

For $i\neq j$, the path $r_i c r_j$ has middle vertex $c$. By Lemma~\ref{lem:distance_decomposition}, $n(r_i)=b_i$ and $n(r_j)=b_j$, so
\begin{equation}
\label{eq:branch_root_contribution}
\eta_T(r_i,r_j)^2=(b_i-b_j)^2.
\end{equation}

\section{Main results}
\label{sec:main_results}

We first construct two infinite families of counterexamples to Theorem~2.1 of Wang et al. \cite{Wang2024}. We then develop an independent proof of Furtula's conjecture by deriving lower bounds for selected contributions of branches of trees rooted at a centroid. We establish the sharpness of the order threshold and complete the characterization of the minimizers for small orders. Finally, we extend the extremal result to the general Trinajsti\'c index, establish the existence of a critical exponent for star minimization at each order $n\geq4$, and derive an asymptotic upper bound for these exponents.

\subsection{Counterexamples to Wang et al.'s theorem}
\label{sec:counterexamples}

Let $T$ be a non-star tree of order $n\geq10$, let $uv\in E(T)$,
and let $A$ be a nonempty set of pendent neighbors of $v$ with
$u\notin A$. Transferring these vertices from $v$ to $u$ gives
the tree $T'$ with
\[
E(T')=\big(E(T)\setminus\{vx:x\in A\}\big)
\cup\{ux:x\in A\}.
\]

Theorem~2.1 of Wang et al. \cite{Wang2024} asserts that $NT(T)>NT(T')$ for every such transformation. The following propositions show that the reverse strict inequality can hold, even when all pendent neighbors of a vertex are transferred to its unique non-pendent neighbor.

\begin{proposition}
\label{prop:counterexample}
For every integer $n\geq10$, there exists a non-star
tree $T\in\mathcal{T}(n)$ for which transferring a
single pendent vertex from a vertex to an adjacent
vertex produces a tree $T'$ satisfying
$NT(T')>NT(T)$.
\end{proposition}

\begin{proof}
Let $T=S(a,b)$, where
\[
a=\left\lfloor\frac{n-2}{2}\right\rfloor,
\qquad
b=\left\lceil\frac{n-2}{2}\right\rceil,
\]
and let $T'=S(a-1,b+1)$, obtained by transferring a pendent vertex from the endpoint incident with $a$ pendent vertices to the other endpoint of the underlying $P_2$.
Since $n\geq10$, we have $a,b\geq4$, and hence
$T$ is a non-star tree.

Setting $s=a+b=n-2$ and $t=b-a\in\{0,1\}$,
we have $ab=(s^2-t^2)/4$.
By Equation~\eqref{eq:double_star}, we obtain
\begin{equation}
\label{eq:double_star_function}
NT(S(a,b))=h_s(t)=
\frac{5s^3+(s^2-s+4)t^2-t^4}{4}.
\end{equation}

The transformation preserves $s$ and increases
$t$ by two. Consequently,
\[
\begin{aligned}
NT(T')-NT(T)
&=h_s(t+2)-h_s(t)=(t+1)(s^2-s-2t^2-4t)\\
&\geq(t+1)(s^2-s-6)>0,
\end{aligned}
\]
since $s\geq8$ and $t\in\{0,1\}$.
\end{proof}

\begin{figure}[!h]
\centering
\begin{tikzpicture}[
    x=0.75cm,y=0.75cm,
    edge/.style={draw=black,line width=.55pt},
    vertex/.style={
        circle,draw=black,fill=black,inner sep=1.4pt
    },
    moved/.style={vertex,fill=white}
]

\begin{scope}
    \draw[edge] (.4,0)--(2.4,0);

    \foreach \t in {155,205,245}
        \draw[edge] (.4,0)--++(\t:1.05)
        node[vertex]{};

    \draw[edge] (.4,0)--++(115:1.05)
        node[moved]{};

    \foreach \t in {-60,-20,20,60}
        \draw[edge] (2.4,0)--++(\t:1.05)
        node[vertex]{};

    \node[vertex] at (.4,0){};
    \node[vertex] at (2.4,0){};

    \node at (1.4,-1.55) {$S(4,4)\;(NT=640)$};
\end{scope}

\draw[->,thick] (4,0)--(5.3,0);

\begin{scope}[shift={(6.5,0)}]
    \draw[edge] (.4,0)--(2.4,0);

    \foreach \t in {155,205,245}
        \draw[edge] (.4,0)--++(\t:1.05)
        node[vertex]{};

    \foreach \t in {-60,-30,0,30}
        \draw[edge] (2.4,0)--++(\t:1.05)
        node[vertex]{};

    \draw[edge] (2.4,0)--++(60:1.05)
        node[moved]{};

    \node[vertex] at (.4,0){};
    \node[vertex] at (2.4,0){};

    \node at (1.4,-1.55) {$S(3,5)\;(NT=696)$};
\end{scope}

\node[font=\small\bfseries] at (4.65,1.45) {(a)};

\begin{scope}[shift={(0,-3.65)}]
    \draw[edge] (0,0)--(2.8,0);

    \foreach \t in {135,180,225}
        \draw[edge] (0,0)--++(\t:.9)
        node[moved]{};

    \foreach \t in {-45,0,45}
        \draw[edge] (2.8,0)--++(\t:.9)
        node[vertex]{};

    \foreach \i in {0,...,4}
        \node[vertex] at ({.7*\i},0){};

    \node[below=3pt,font=\scriptsize]
        at (0,0) {$v_1$};
    \node[below=3pt,font=\scriptsize]
        at (.7,0) {$v_2$};

    \node at (1.4,-1.55) {$H_{3,3}\;(NT=816)$};
\end{scope}

\draw[->,thick] (4,-3.65)--(5.3,-3.65);

\begin{scope}[shift={(6.5,-3.65)}]
    \draw[edge] (0,0)--(2.8,0);

    \foreach \t in {45,90,135}
        \draw[edge] (.7,0)--++(\t:.9)
        node[moved]{};

    \foreach \t in {-45,0,45}
        \draw[edge] (2.8,0)--++(\t:.9)
        node[vertex]{};

    \foreach \i in {0,...,4}
        \node[vertex] at ({.7*\i},0){};

    \node[below=3pt,font=\scriptsize]
        at (0,0) {$v_1$};
    \node[below=3pt,font=\scriptsize]
        at (.7,0) {$v_2$};

    \node at (1.4,-1.55) {$H'_{3,3}\;(NT=846)$};
\end{scope}

\node[font=\small\bfseries]
    at (4.65,-2.2) {(b)};

\end{tikzpicture}

\caption{Counterexamples to the pendent-vertex
transformation: (a) the transfer of a single pendent
vertex; (b) the simultaneous transfer of all pendent
vertices adjacent to $v_1$.
Open circles denote the transferred vertices.
The values in parentheses are the corresponding
Trinajsti\'c indices.}
\label{fig:counterexamples}
\end{figure}
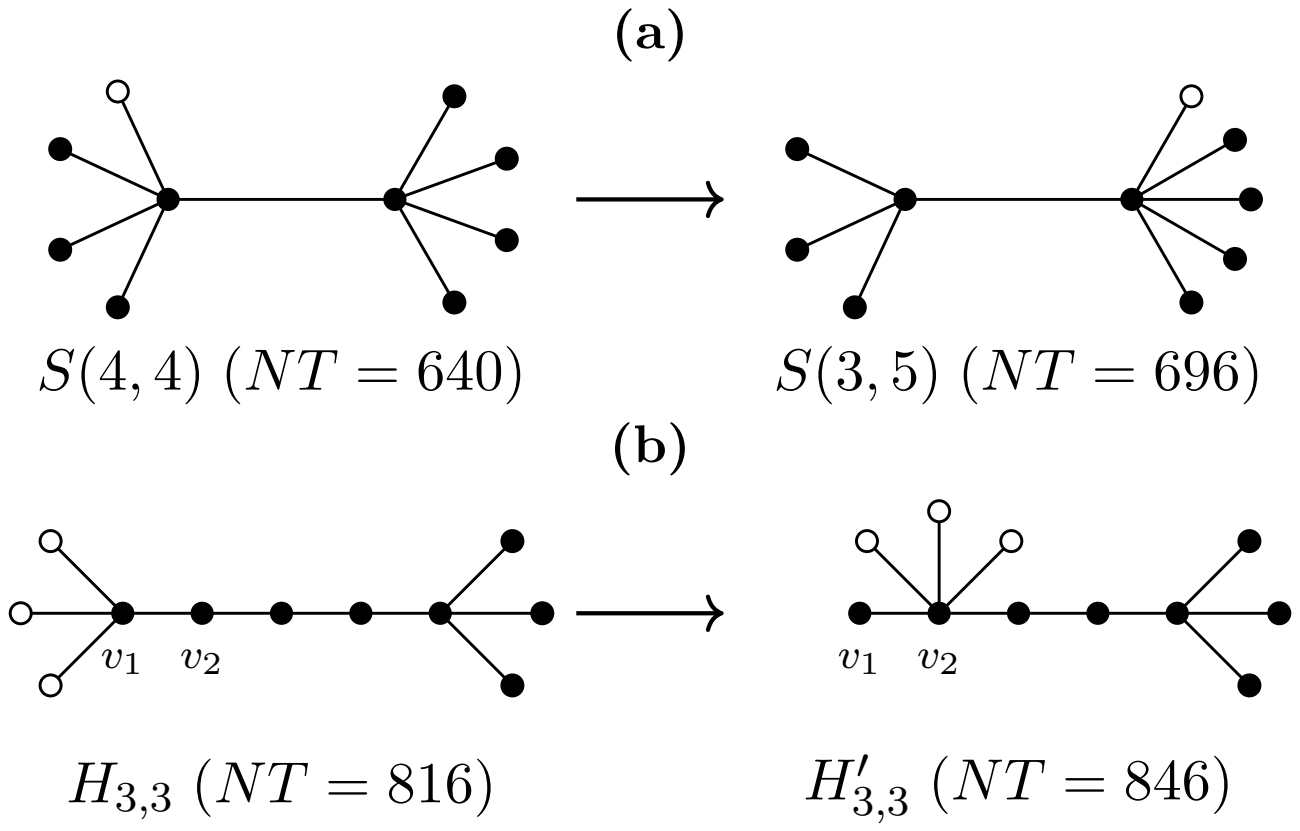

In Figure~\ref{fig:counterexamples}(a), $n=10$ and the transfer
from $S(4,4)$ to $S(3,5)$ increases the index by $696-640=56$.

We next transfer all pendent neighbors of a vertex.
Let $H_{a,b}=D(a,5,b)$ with underlying path $v_1v_2v_3v_4v_5$.
Moving all $a$ pendent neighbors of $v_1$ to $v_2$ gives $H'_{a,b}$.

\begin{proposition}
\label{prop:counterexample_all}
For every integer $n\geq10$, there exists a non-star
tree $T\in\mathcal{T}(n)$ for which transferring all
pendent vertices adjacent to a vertex to its unique
non-pendent neighbor produces a tree $T'$ satisfying
$NT(T')>NT(T)$.
\end{proposition}

\begin{proof}
Let $H=H_{a,b}$ and $H'=H'_{a,b}$, where
\[
a=\left\lceil\frac{n-5}{2}\right\rceil,
\qquad
b=\left\lfloor\frac{n-5}{2}\right\rfloor,
\]
and set $\delta=a-b$. Since $n\geq10$, we have $a\geq3$ and $b\geq2$. Thus, $H$ is a non-star tree, and $v_2$ is the unique non-pendent neighbor of $v_1$. Denote by $A$ and $B$ the sets of pendent vertices attached to $v_1$ and $v_5$ in $H$, respectively, and let $x\in A$ and $y\in B$.

By Lemma~\ref{lem:distance_decomposition},
the affected pair types, their multiplicities,
and the corresponding values of $\eta$
are given in Table~\ref{tab:counterexample_pairs}.

\begin{table}[!h]
\centering
\caption{Pair types affected by the transformation
from $H_{a,b}$ to $H'_{a,b}$.}
\label{tab:counterexample_pairs}
\begin{tabular}{cccc}
\toprule
$(u,v)$ & Multiplicity
& $\eta_H(u,v)$ & $\eta_{H'}(u,v)$\\
\midrule
$(v_1,v_2)$ & $1$ & $\delta-3$ & $-(n-2)$\\
$(v_1,v_3)$ & $1$ & $\delta-2$ & $-(b+2)$\\
$(x,v_1)$ & $a$ & $-(n-2)$ & $0$\\
$(x,v_2)$ & $a$ & $-(b+3)$ & $-(n-2)$\\
$(x,v_3)$ & $a$ & $\delta-3$ & $-(b+2)$\\
$(x,v_4)$ & $a$ & $\delta-2$ & $\delta-1$\\
$(x,v_5)$ & $a$ & $\delta-1$ & $\delta$\\
$(x,y)$ & $ab$ & $\delta$ & $\delta+1$\\
\bottomrule
\end{tabular}
\end{table}

For example, deleting the edge $v_1v_2$ yields
components of orders $a+1$ and $b+4$ in $H$,
and $1$ and $n-1$ in $H'$. Thus,
$\eta_H(v_1,v_2)=\delta-3$ and
$\eta_{H'}(v_1,v_2)=-(n-2)$. Pairs of vertices within the same pendent set
contribute zero in both trees.
All other pairs involving vertices of $A$ are
listed in Table~\ref{tab:counterexample_pairs}.

For pairs whose endpoints do not belong to $A$, the corresponding paths are unchanged. Such a transfer can change the orders of the endpoint components only if the midpoint is on the edge $v_1v_2$ or is one of its endpoints. Since $v_1$ cannot be an internal vertex of a path whose endpoints are outside $A$, the only possible midpoints are the midpoint of $v_1v_2$ and the vertex $v_2$. Among these pairs, the only ones with such midpoints are $\{v_1,v_2\}$ and $\{v_1,v_3\}$, respectively. Thus all remaining contributions are unchanged.

Summing the differences of the squared values
of $\eta$, weighted by their multiplicities,
and using $n=a+b+5$ and $\delta=a-b$, we obtain
\begin{equation}
\label{eq:double_broom_difference}
NT(H')-NT(H)
=a(4b+9\delta+2b\delta-\delta^2-2).
\end{equation}

If $n$ is odd, then $\delta=0$ and $a=b$,
whereas if $n$ is even, then $\delta=1$ and $b=a-1$.
Consequently,
\[
NT(H')-NT(H)=
\begin{cases}
2a(2a-1), & n\text{ odd},\\
6a^2, & n\text{ even}.
\end{cases}
\]

Since $a\geq3$, both expressions are strictly
positive, which completes the proof.
\end{proof}

In Figure~\ref{fig:counterexamples}(b), $n=11$ and the transfer
from $H_{3,3}$ to $H'_{3,3}$ increases the index by $846-816=30$.

Propositions~\ref{prop:counterexample} and~\ref{prop:counterexample_all} disprove the monotonicity asserted in Theorem~2.1 of Wang et al. \cite{Wang2024}, on which their proof of Furtula's conjecture relies. They do not disprove the conjecture itself. We now give an independent proof of Theorem~\ref{thm:main_result}.

\subsection{A reduction within a rooted branch}
\label{sec:branch_reduction}

We bound selected contributions in each branch rather than require
the index of the entire tree to decrease. Root $T\in\mathcal T(n)$,
$n\geq11$, at a centroid $c$ and let $R$ be a branch with root $r$.
Since $d(c)\geq2$, we may choose a neighbor $z$ of $c$ outside $R$.

Pair each $w\in V(R)$ with every other vertex on $P_{wz}$,
omitting only $\{r,z\}$. Thus,
\[
\mathcal{P}(R)=
\left(
\bigcup_{w\in V(R)}
\big\{\{w,h\}:h\in V(P_{wz})\setminus\{w\}\big\}
\right)
\setminus\big\{\{r,z\}\big\}.
\]

Denote the sum of their contributions by
\begin{equation}
\label{eq:branch_partial_sum}
P(R)=
\sum_{\{w,h\}\in\mathcal{P}(R)}
\eta_T(w,h)^2.
\end{equation}

\begin{figure}[!h]
\centering
\begin{tikzpicture}[
    x=.60cm,y=.60cm,
    edge/.style={draw=black,line width=.55pt},
    vertex/.style={
        circle,draw=black,fill=black,inner sep=1.5pt
    },
    centroid/.style={
        circle,draw=black,fill=white,
        inner sep=2.2pt,line width=.8pt
    },
    branch/.style={
        draw=black,dashed,rounded corners=5pt,
        line width=.5pt
    },
    selected/.style={draw=black,line width=1.3pt},
    font=\small
]

\foreach \i in {0,1}{

\begin{scope}[shift={({5.5*\i},0)}]
    \draw[branch]
        (-1.85,-3.65) rectangle (1.85,-.65);
    \draw[edge] (-2.1,2)--(-1.4,1.25)--(0,.4);
    \draw[edge] (2.1,2)--(1.4,1.25)--(0,.4);

    \draw[edge] (-1.4,1.25)--(-.8,2);
    \draw[edge] (1.4,1.25)--(.8,2);
    \draw[edge] (0,.4)--(0,-1);
    \draw[edge] (0,-1)--(-.9,-2);
    \draw[edge] (0,-1)--(.9,-2);

    \draw[edge] (-.9,-2)--(-1.4,-3.1);
    \draw[edge] (-.9,-2)--(-.4,-3.1);
    \draw[edge] (.9,-2)--(.9,-3.1);
    \ifnum\i=0
        \draw[selected]
            (-1.4,-3.1)--(-.9,-2)--(0,-1)
            --(0,.4)--(-1.4,1.25);
    \else
        \draw[selected]
            (-1.4,-3.1)--(-.9,-2)--(0,-1)
            --(0,.4)--(1.4,1.25);
    \fi
    \foreach \x/\y in {
        -2.1/2,-1.4/1.25,-.8/2,
         2.1/2,1.4/1.25,.8/2}
        \node[vertex] at (\x,\y){};
    \foreach \x/\y in {
        0/-1,-.9/-2,.9/-2,
        -1.4/-3.1,-.4/-3.1,.9/-3.1}
        \node[vertex] at (\x,\y){};
    \node[centroid] at (0,.4){};
    \node[left]  at (-1.4,1.25) {$z$};
    \node[right] at (1.4,1.25) {$z'$};
    \node[right] at (0,.4) {$c$};
    \node[right=3pt] at (0,-1) {$r=m$};

    \node[below] at (-1.4,-3.1) {$w$};
    \node at (1.45,-3.3) {$R$};
    \ifnum\i=0
        \node at (0,-4.15) {$(a)\quad P_{wz}$};
    \else
        \node at (0,-4.15) {$(b)\quad P_{wz'}$};
    \fi

\end{scope}
}

\end{tikzpicture}
\caption{Illustration of the selected paths
(a) $P_{wz}$ and (b) $P_{wz'}$ for two distinct
neighbors $z$ and $z'$ of the centroid $c$
outside the branch $R$.
Thick edges indicate the selected paths,
the dashed contour indicates the branch $R$,
and $m=r$ is their common middle vertex.}
\label{fig:selected_paths}
\end{figure}
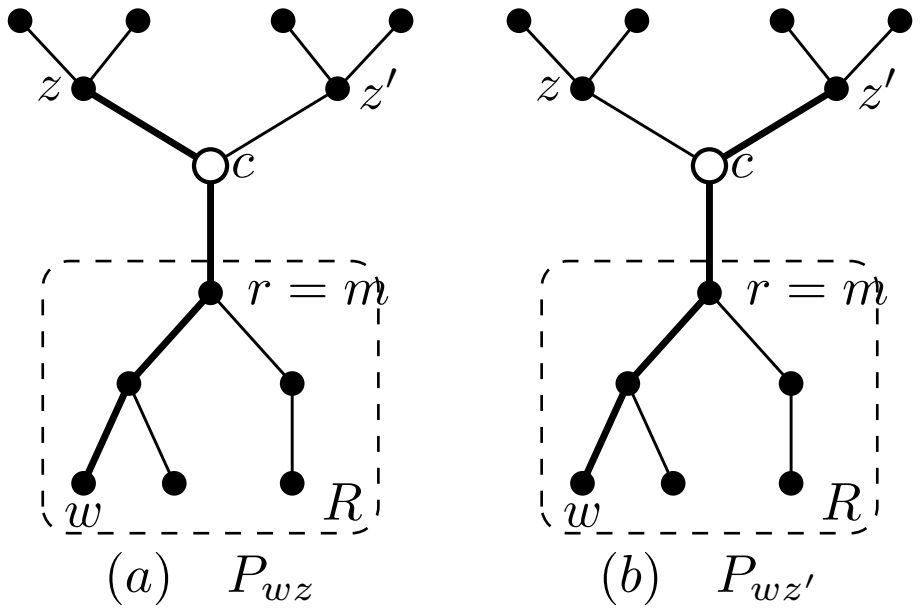

Although $\mathcal{P}(R)$ may depend on $z$, the value of $P(R)$ depends only on the rooted branch $R$ and the order $n$ of the ambient tree. To see this, consider a selected pair $\{w,h\}$, oriented so that $h$ lies on the path from $w$ to $z$. Its midpoint lies strictly before $c$, since the pair $\{r,z\}$ is excluded. If the midpoint is the middle of an edge joining a vertex $j\in V(R)$ to its parent, Lemma~\ref{lem:distance_decomposition} gives
\[
|\eta_T(w,h)|=n-2|V(T_j)|.
\]
If the midpoint is a vertex $j\in V(R)$ and $i$ is the child of $j$ on the path to $w$, then
\[
|\eta_T(w,h)|=n-|V(T_i)|-|V(T_j)|.
\]
Both expressions are non-negative by Equation~\eqref{eq:subtree_order}. They depend only on $n$ and the relevant subtree orders within $R$. In particular, replacing $z$ by another neighbor $z'$ of $c$ outside $R$ merely replaces the selected pairs $\{w,z\}$ by $\{w,z'\}$ for $w\neq r$. Their paths have the same midpoint (Figure~\ref{fig:selected_paths}), so their contributions are equal. This proves the claimed independence.

The sets $\mathcal P(R_i)$ are pairwise disjoint. Indeed, a selected pair contained in one branch or incident with $c$ determines its branch uniquely. A selected pair joining distinct branches has one endpoint at distance one from $c$ and the other at distance at least two; the latter determines its branch uniquely. In particular, no pair of distinct branch roots belongs to any $\mathcal P(R_i)$. By non-negativity and Equation~\eqref{eq:branch_root_contribution},
\begin{equation}
\label{eq:whole}
NT(T)\geq\sum_{i=1}^{d}P(R_i)+\sum_{1\leq i<j\leq d}(b_i-b_j)^2.
\end{equation}

Since $NT(S_n)=(n-1)W=\sum_{i=1}^d b_iW$, we compare $P(R)$
with $bW$ for a branch of order $b$.

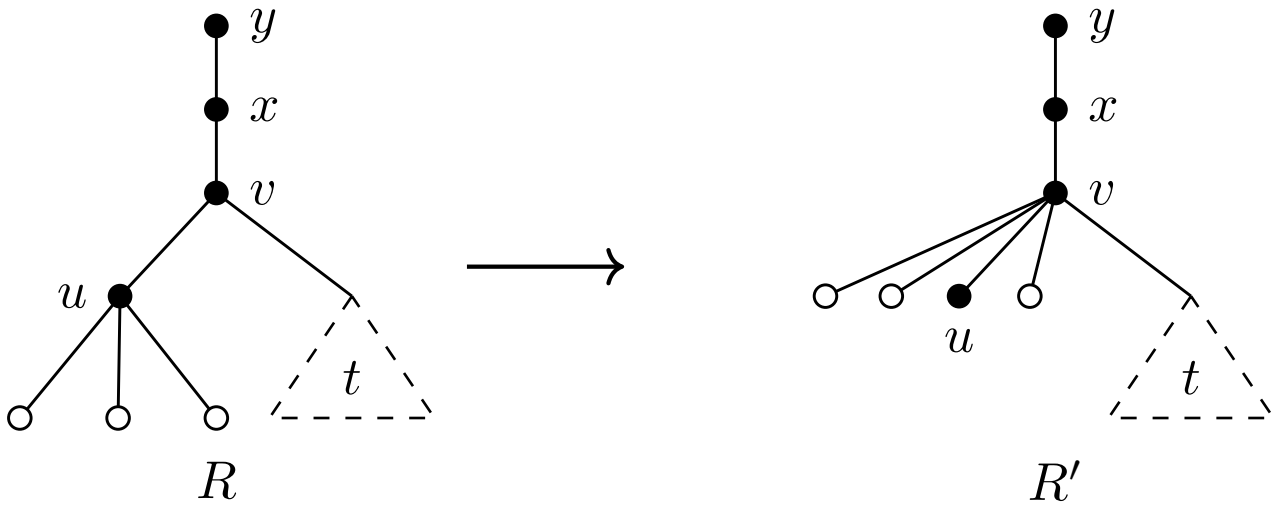
\begin{figure}[!h]
\centering
\begin{tikzpicture}[
    x=.65cm,y=.65cm,
    edge/.style={draw=black,line width=.55pt},
    vertex/.style={
        circle,draw=black,fill=black,inner sep=1.5pt
    },
    moved/.style={vertex,fill=white},
    component/.style={
        draw=black,dashed,line width=.5pt
    },
    font=\small
]

\begin{scope}

    \draw[edge] (0,1.7)--(0,0)--(-.98,-1.05);
    \draw[edge] (0,0)--(1.38,-1.05);

    \draw[component]
        (1.38,-1.05)--(.54,-2.29)
        --(2.22,-2.29)--cycle;

    \node at (1.38,-1.88) {$t$};

    \foreach \j in {-2,-1,0}
        \draw[edge] (-.98,-1.05)--(\j,-2.29)
        node[moved]{};

    \node[vertex,label=right:$y$] at (0,1.7){};
    \node[vertex,label=right:$x$] at (0,.85){};
    \node[vertex,label=right:$v$] at (0,0){};
    \node[vertex,label=left:$u$] at (-.98,-1.05){};

    \node at (0,-2.92) {$R$};

\end{scope}

\draw[->,line width=.8pt]
    (2.55,-.75)--(4.15,-.75);

\begin{scope}[xshift=5.55cm]

    \draw[edge] (0,1.7)--(0,0)--(-.98,-1.05);
    \draw[edge] (0,0)--(1.38,-1.05);

    \draw[component]
        (1.38,-1.05)--(.54,-2.29)
        --(2.22,-2.29)--cycle;

    \node at (1.38,-1.88) {$t$};

    \foreach \j in {-2.34,-1.67,-.26}
        \draw[edge] (0,0)--(\j,-1.05)
        node[moved]{};

    \node[vertex,label=right:$y$] at (0,1.7){};
    \node[vertex,label=right:$x$] at (0,.85){};
    \node[vertex,label=right:$v$] at (0,0){};
    \node[vertex,label=below:$u$] at (-.98,-1.05){};

    \node at (0,-2.92) {$R'$};

\end{scope}

\end{tikzpicture}
\caption{Structural transformation from $R$ to
$R'$ for $p=4$. Open circles denote the transferred
pendent vertices. The dashed triangle represents
the other subtrees rooted at the children of $v$,
containing a total of $t$ vertices.}
\label{fig:lift}
\end{figure}

Consider the transfer in Figure~\ref{fig:lift}. A non-root vertex
$u$ and its $p-1\geq1$ children, all leaves, form a subtree of
order $p$. If $v$ is its parent and the other child subtrees of $v$
have total order $t$, then $a=|V(T_v)|=p+1+t$.
Since $v\neq c$, Equation~\eqref{eq:subtree_order} gives
$a\leq\lfloor n/2\rfloor$. 
%
Setting $q=n-2(p+1)$, we obtain $n-2a=q-2t\geq0$, and hence $0\leq2t\leq q$.

Moving all $p-1$ leaves from $u$ to $v$ gives a tree $T'$ in which the branch $R$ is replaced by a branch $R'$ of the same order. All branch orders are preserved, so $c$ remains a centroid. In what follows, $P(R)$ and $P(R')$ refer to the contributions in $T$ and $T'$, respectively.

\begin{lemma}
\label{lem:move}
Let $T\in\mathcal{T}(n)$, with $n\geq11$, be rooted
at a centroid $c$, and let $R$ be a branch of $T$
at $c$, rooted at $r$.
Suppose that $R$ contains a vertex $u\neq r$
with $p-1\geq1$ children, all leaves, and let
$v$ be its parent. Let $t$ be the total number of vertices in the subtrees rooted at the children of $v$ other than
$u$, and set $q=n-2(p+1)$.
If $R'$ is obtained from $R$ by transferring
all $p-1$ children of $u$ to $v$, then
\begin{equation}
P(R)-P(R')\geq
(p-1)\big[(q+1)^2-3p+2t(p+2q-2t)\big].
\end{equation}
\end{lemma}

\begin{proof}
Let $x$ and $y$ be the two consecutive vertices
following $v$ on the path from $v$ to $z$,
as illustrated in Figure~\ref{fig:lift}.
If $v=r$, then $x=c$ and $y=z$.
Let $w$ be any one of the $p-1$ children of $u$. Before the transformation, the path from $w$
to $z$ begins with $w,u,v,x,y$, whereas after
the transformation it begins with $w,v,x,y$.

Orient each selected pair from its initial vertex in $R$ towards $z$, as in the definition of $\mathcal P(R)$. For a pair starting at a vertex other than $u$ or one of its former children, the path is unchanged. Its midpoint cannot lie on the edge $uv$ or in $T_u$. If the midpoint is $v$, the transferred vertices lie outside the two endpoint components both before and after the transformation. Otherwise, moving the leaves across $uv$ does not change the orders of the endpoint components, since the midpoint is disjoint from $uv$. Hence the contributions of all such pairs remain unchanged by Lemma~\ref{lem:distance_decomposition}.

We first consider the selected pairs starting
at $u$ or $w$ and ending at or before $y$.
Their absolute differences are given in
Table~\ref{tab:branch_contributions}, where
$a=p+1+t$.

\begin{table}[!h]
\centering
\caption{Absolute differences associated with
the selected pairs before and after the
transformation from $R$ to $R'$.}
\label{tab:branch_contributions}
\small
\begin{tabular}{ccll}
\toprule
Branch & Start & Ends & Absolute differences\\
\midrule
$R$ & $u$ & $v,x,y$
& $n-2p,\ n-a-p,\ n-2a$\\
$R$ & $w$ & $u,v,x,y$
& $n-2,\ n-p-1,\ n-2p,\ n-a-p$\\
\midrule
$R'$ & $u,w$ & $v,x,y$
& $n-2,\ n-a-1,\ n-2a$\\
\bottomrule
\end{tabular}
\end{table}

For instance, in $R$, the middle edge of the path
$wuvx$ is $uv$, separating components of orders
$p$ and $n-p$.
Similarly, the middle vertex of $wuvxy$ is $v$,
with endpoint components of orders $p$ and $n-a$.
Hence, $|\eta_T(w,x)|=n-2p$, and $|\eta_T(w,y)|=n-a-p$.

Consider a selected pair starting at $w$ and ending beyond $y$ on the path to $z$. Its original path has at least five edges, so its midpoint lies strictly above $v$, towards $c$. After the transfer, the initial segment $wuv$ is replaced by $wv$, so the path is shortened by one edge and its midpoint moves half an edge towards its terminal vertex. Writing $D=d_T(w,c)\geq3$, the original path has length at most $D+1$. Measured along the original path from $w$, the position of the shifted midpoint is at most $(D+2)/2<D$. Thus both midpoints lie strictly before $c$.

The orders of the subtrees rooted at $v$ and its ancestors are preserved by the transfer. Let $h,h'$ be consecutive vertices in $R$ along the path towards $c$, with $h'$ the parent of $h$, and put $s=|V(T_h)|$ and $s'=|V(T_{h'})|$. By Equations~\eqref{eq:subtree_order} and~\eqref{eq:subtree_monotonicity}, $s<s'\leq\lfloor n/2\rfloor$. The absolute differences associated with the midpoint of $hh'$, the vertex $h'$, and the midpoint of the edge joining $h'$ to its parent are, respectively,
\[
n-2s\geq n-s-s'\geq n-2s'\geq0.
\]
This follows directly from the midpoint formulas established above. Therefore, a shift from the middle of $hh'$ to $h'$ or from $h'$ to the middle of its parent edge cannot increase the squared difference. Applying this observation to the original and shifted midpoints shows that the contributions of the selected pairs starting at $w$ and ending beyond $y$ cannot increase.

For a selected pair starting at $u$ and ending beyond $y$, the path and its midpoint, which lies strictly above $v$, remain unchanged. The relevant subtree orders are preserved, so these contributions are also unchanged.

To obtain a lower bound on $P(R)-P(R')$, it is therefore sufficient to consider the contributions in Table~\ref{tab:branch_contributions}.
There are $p-1$ copies of the row corresponding
to $w$ in $R$ and $p$ copies of the last row
corresponding to $u$ and its former children
in $R'$.

Squaring the absolute differences and using
$W=(n-2)^2$, we obtain
\[
\begin{aligned}
P(R)-P(R')&\geq
(n-2p)^2+(n-a-p)^2+(n-2a)^2\\
&+(p-1)\big[W+(n-p-1)^2+(n-2p)^2+(n-a-p)^2\big]\\
&-p\big[W+(n-a-1)^2+(n-2a)^2\big].
\end{aligned}
\]

Substituting $a=p+1+t$ and $n=2p+2+q$,
and simplifying, yields
\[
P(R)-P(R')\geq
(p-1)\big[(q+1)^2-3p+2t(p+2q-2t)\big],
\]
as required.
\end{proof}

By Lemma~\ref{lem:move}, the structural
transformation strictly decreases $P(R)$
whenever
\begin{equation}
\label{eq:reduction_condition}
(q+1)^2-3p+2t(p+2q-2t)>0.
\end{equation}
When no vertex satisfies this sufficient condition, we estimate the selected contributions directly.

\subsection{Lower bounds for rooted branches}
\label{sec:branch_bounds}

By Equations~\eqref{eq:whole} and~\eqref{eq:star_index},
since $\sum_{i=1}^d b_i=n-1$, we have
\begin{equation}
\label{eq:global_branch_difference}
\begin{aligned}
NT(T)-NT(S_n)\geq
\sum_{i=1}^{d}\big[P(R_i)-b_iW\big]+\sum_{1\leq i<j\leq d}(b_i-b_j)^2.
\end{aligned}
\end{equation}

For a branch $R$ of order $b$, we compare $P(R)$ with the contribution
of $b$ pendent edges of $S_n$ by defining the excess
\begin{equation}
\label{eq:branch_difference}
\sigma(R)=P(R)-bW,
\end{equation}
where $W=(n-2)^2$ and $P(R)$ is given by
Equation~\eqref{eq:branch_partial_sum}.

\begin{figure}[!h]
\centering
\begin{tikzpicture}[
    x=.70cm,y=.70cm,
    edge/.style={draw=black,line width=.55pt},
    selected/.style={draw=black,line width=1.3pt},
    vertex/.style={
        circle,draw=black,fill=black,inner sep=1.5pt
    },
    centroid/.style={
        circle,draw=black,fill=white,
        inner sep=2.2pt,line width=.8pt
    },
    branch/.style={
        draw=black,dashed,rounded corners=5pt,
        line width=.5pt
    },
    font=\small
]

\begin{scope}
    \draw[branch]
        (-.7,-1.35) rectangle (.7,.35);
    \draw[edge] (0,1)--(-1.45,2);
    \draw[edge] (0,1)--(1.45,2);

    \foreach \x/\y in {
        -2.2/2.8,-1.45/3.1,-.7/2.8}
        \draw[edge] (-1.45,2)--(\x,\y)
        node[vertex]{};

    \foreach \x/\y in {
        .7/2.8,1.45/3.1,2.2/2.8}
        \draw[edge] (1.45,2)--(\x,\y)
        node[vertex]{};
    \draw[selected]
        (0,-1)--(0,0)--(0,1)--(-1.45,2);
    \node[vertex] at (-1.45,2){};
    \node[vertex] at (1.45,2){};
    \node[centroid] at (0,1){};
    \node[vertex] at (0,0){};
    \node[vertex] at (0,-1){};
    \node[left] at (-1.45,2) {$z$};
    \node[right] at (0,1) {$c$};
    \node[right] at (0,0) {$r$};
    \node[right] at (0,-1) {$w$};
    \node at (-.4,-.75) {$R$};
    \node at (0,-1.95) {$(a)$ Branch $R$};
    \node at (0,-2.5) {$P(R)=243$};

\end{scope}

\begin{scope}[shift={(6.3,0)}]
    \foreach \ang in {
        18,54,90,126,162,198,270,342}
        \draw[edge] (0,1)--++(\ang:1.65)
        node[vertex]{};
    \foreach \ang in {234,306}
        \draw[selected] (0,1)--++(\ang:1.65)
        node[vertex]{};
    \node[centroid] at (0,1){};
    \node at (0,-1.95) {$(b)$ Star $S_{11}$};
    \node at (0,-2.5) {$bW=162$};

\end{scope}

\node at (3.15,-3.2)
    {$\sigma(R)=P(R)-bW=81>0$};

\end{tikzpicture}

\caption{Illustration of the difference $\sigma(R)$
for $n=11$ and $b=2$.
In (a), the dashed contour indicates the branch $R$,
and thick edges indicate the path $P_{wz}$.
In (b), the two thick edges contribute $bW$
to the Trinajsti\'c index of the star $S_{11}$.}
\label{fig:branch_comparison}
\end{figure}
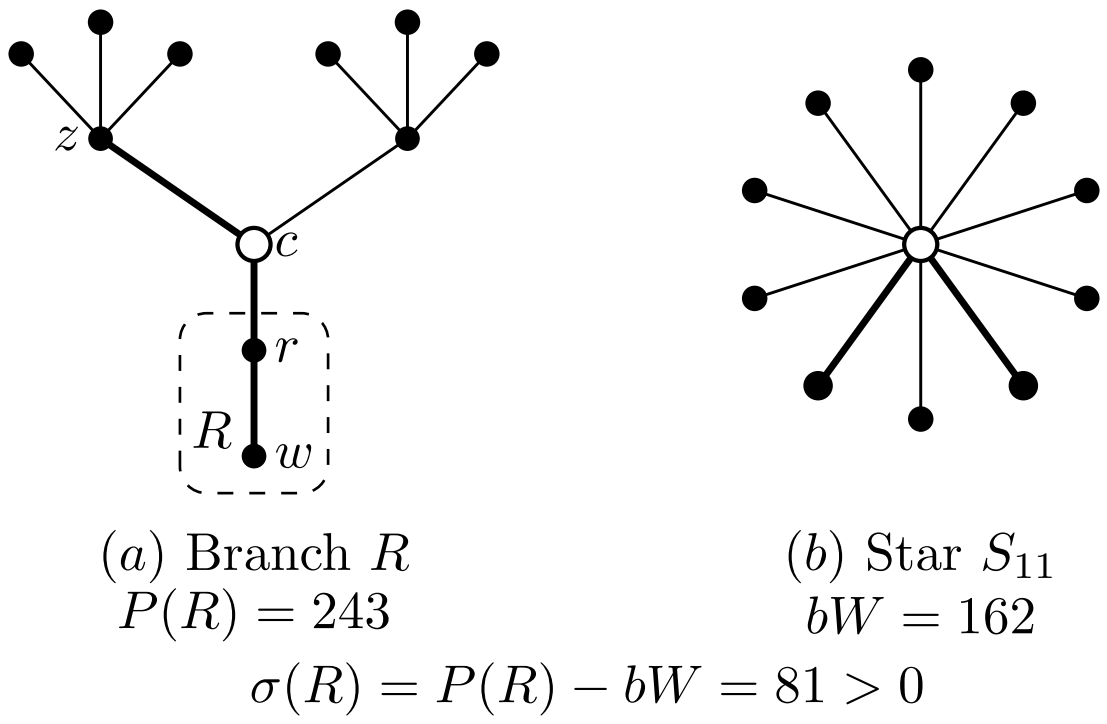

In Figure~\ref{fig:branch_comparison}(a), the pairs $\{r,c\}$,
$\{w,r\}$, $\{w,c\}$ and $\{w,z\}$ give $P(R)=49+81+64+49=243$.
Thus $\sigma(R)=243-162=81$. If $b=1$, only $\{r,c\}$ is
selected, so $P(R)=W$ and $\sigma(R)=0$. The following lemma establishes lower bounds for $\sigma(R)$ for all branches of order
$b\geq2$.

\begin{lemma}
\label{lem:stop}
Let $T\in\mathcal{T}(n)$, with $n\geq11$, be rooted
at a centroid $c$, and let $R$ be a branch of $T$
at $c$ of order $2\leq b\leq\lfloor n/2\rfloor$.
Then the following statements hold.

\begin{enumerate}
\item[(i)] If $n\in\{12,14,16\}$, then
\[
\begin{cases}
\sigma(R)>45, & b<n/2,\\
\sigma(R)\geq-45, & b=n/2.
\end{cases}
\]

\item[(ii)] If $n\notin\{12,14,16\}$, then
$\sigma(R)\geq0$, with equality if and only if
$n=11$ and $R$ consists of its root, its unique
child, and three leaves adjacent to that child.
\end{enumerate}
\end{lemma}

\begingroup
\emergencystretch=1em
\begin{proof}
Apply the transformation of Lemma~\ref{lem:move} as long as there exists a non-root vertex with at least one child, all of them leaves, satisfying Equation~\eqref{eq:reduction_condition}. Each application preserves the branch order and the centroid, strictly decreases $P(R)$, and decreases the number of vertices having children in $R$ by exactly one: $u$ becomes a leaf, whereas its parent $v$ remains a non-leaf. Hence the procedure terminates after finitely many steps.

Since $b$ and $W$ are preserved, each step also strictly decreases $\sigma(R)$. A lower bound for the terminal branch is consequently a lower bound for the original branch; if any transformation is performed, the original excess is strictly greater than the terminal excess. We continue to denote the terminal branch by $R$ and distinguish two cases.

\medskip
\noindent
\textbf{Case 1. Every vertex of $R$ other than
its root is a leaf.} In this case, $R$ consists of its root $r$
and $b-1$ leaves adjacent to $r$. By Lemma~\ref{lem:distance_decomposition},
the pair formed by $r$ and the centroid $c$
contributes $(n-2b)^2$ to $P(R)$.
For each leaf $w$ of $R$, the selected pairs
$\{w,r\}$, $\{w,c\}$, and $\{w,z\}$ contribute
$W$, $(n-b-1)^2$, and $(n-2b)^2$,
respectively. Consequently, $P(R)=(n-2b)^2+(b-1)\big[W+(n-b-1)^2+(n-2b)^2\big]$. Subtracting $bW$ and simplifying, we obtain
\begin{equation}
\label{eq:star_branch_difference}
\begin{aligned}
\sigma(R)
=(b-1)\big[&(n-2b)^2+(n-b-1)(n-b-5)\big].
\end{aligned}
\end{equation}

Since $n\geq11$ and $b\leq\lfloor n/2\rfloor$,
we have $n-b-5\geq1$.
Thus, $\sigma(R)>0$ for every $b\geq2$. Furthermore, suppose that $n\in\{12,14,16\}$
and $b<n/2$.
Then $n-2b\geq2$ and $n-b\geq7$.
Therefore, $ (n-2b)^2+(n-b-1)(n-b-5)
\geq4+6\cdot2=16$. For $b\geq4$, it follows that $\sigma(R)\geq16(b-1)\geq48>45$.

For each fixed $b\in\{2,3\}$, the right-hand side of Equation~\eqref{eq:star_branch_difference} is increasing in $n$ for $n\geq12$, since both non-negative summands inside the brackets increase. Its smallest values for $n\in\{12,14,16\}$ are therefore attained at $n=12$ and equal $109$ and $136$, respectively. When $b=n/2$, the already established positivity implies the required lower bound $-45$. This proves both statements of the lemma in Case~1.

\medskip
\noindent
\textbf{Case 2. There exists a non-root vertex
of $R$ having at least one child.} Choose such a vertex $u$ at maximum distance from the centroid $c$. By the choice of $u$, all its children are leaves. Let $v$ be the parent of $u$, and define
$p$, $q$, $t$, and $a$ as in
Lemma~\ref{lem:move} and Figure~\ref{fig:lift}. Since $R$ is terminal under Equation~\eqref{eq:reduction_condition}, we have
\begin{equation}
\label{eq:stop}
(q+1)^2+2t(p+2q-2t)\leq3p,
\end{equation}
where $0\leq2t\leq q$. We now estimate $P(R)$ by considering only the selected pairs starting at $u$, at its $p-1$ children, and the pair $\{v,x\}$,
where $x$ is the parent of $v$. By Table~\ref{tab:branch_contributions},
the pairs starting at $u$ and at its children
give
\[
\begin{aligned}
P(R) &\geq
(n-2p)^2+(n-a-p)^2+(n-2a)^2+(p-1)\big[W+(n-p-1)^2 \\
&+(n-2p)^2+(n-a-p)^2\big]+(n-2a)^2,
\end{aligned}
\]
where the last term corresponds to the pair $\{v,x\}$. All these pairs are distinct members of $\mathcal P(R)$, so the inequality follows by discarding only non-negative contributions. Since $n-2p=q+2$,$n-a-p=q+1-t$,$n-p-1=p+q+1$, $n-2a=q-2t$, and $W=(2p+q)^2$, subtracting $bW$ from the preceding inequality yields
\begin{equation}
\label{eq:count}
\begin{aligned}
\sigma(R) &\geq
(p-1)(p+q+1)^2+p(q+2)^2+p(q+1-t)^2+2(q-2t)^2\\
&-(b-p+1)(2p+q)^2.
\end{aligned}
\end{equation}

We distinguish two subcases according to
the value of $p$.

\medskip
\noindent
\textbf{Subcase 2.1. $p\geq11$.} By Equation~\eqref{eq:stop}, we have $(q+1)^2\leq3p$. For $p\geq11$, we have $(p/2+1)^2-3p=p(p-8)/4+1>0$. Consequently, $q<p/2$, and in particular $q\leq p/2$. Furthermore, since
$n=2p+2+q$ and $b\leq n/2$, we obtain $b-p+1\leq2+\frac{q}{2}$.

Discarding the non-negative terms
$p(q+1-t)^2$ and $2(q-2t)^2$ in
Equation~\eqref{eq:count}, it follows that
\[
\begin{aligned}
\sigma(R) &\geq (p-1)(p+q+1)^2+p(q+2)^2-\left(2+\frac{q}{2}\right)(2p+q)^2\\
&=p^3-7p^2+(3-4q)p-\frac{q^3}{2}-3q^2-2q-1.
\end{aligned}
\]

\noindent Using $0\leq q\leq p/2$, we obtain
\[
\begin{aligned}
\sigma(R)
&\geq p^3-7p^2+3p-2p^2-\frac{p^3}{16}
-\frac{3p^2}{4}-p-1\\
&=p^2\left(\frac{15p}{16}
-\frac{39}{4}\right)+2p-1>0.
\end{aligned}
\]

Since $n=2p+2+q\geq24$, none of the exceptional orders occurs in this subcase, and statement (ii) follows.

\medskip
\noindent
\textbf{Subcase 2.2. $p\leq10$.} Since $(q+1)^2\leq3p\leq30$,
we have $0\leq q\leq4$. We first show that $t=0$.
Suppose, to the contrary, that $t\geq1$.
Since $2t\leq q$, we have $q\geq2$ and $2q-2t\geq q\geq2$. By Equation~\eqref{eq:stop}, $3p\geq(q+1)^2+2t(p+2q-2t)\geq9+2(p+2)=2p+13$. This implies $p\geq13$, contradicting
$p\leq10$. Therefore, $t=0$,
and $u$ is the unique child of $v$. Set $M=\left\lfloor\frac{n}{2}\right\rfloor
=p+1+\left\lfloor\frac{q}{2}\right\rfloor$. Let $L_b(p,q)$ denote the right-hand side of Equation~\eqref{eq:count} for $t=0$. Thus, $L_b(p,q) =(p-1)(p+q+1)^2+p(q+2)^2+p(q+1)^2+2q^2-(b-p+1)(2p+q)^2$. Since $b\leq M$, we have
\begin{equation}
\label{eq:bound_M}
\begin{aligned}
\sigma(R)&\geq L_b(p,q)=L_M(p,q)+(M-b)W.
\end{aligned}
\end{equation}

The admissible values of $p$ and $q$ are
determined by the conditions
$n=2p+2+q\geq11$,
$(q+1)^2\leq3p$, and $p\leq10$. For these values, the expressions for $L_M(p,q)$ are presented in
Table~\ref{tab:branch_lower_bounds}.

\begin{table}[!h]
\centering
\caption{Expressions for the lower bound
$L_M(p,q)$ for the admissible values of
$p$ and $q$ in Subcase 2.2.}
\label{tab:branch_lower_bounds}
\small
\begin{tabular}{ccl}
\toprule
$q$ & Range of $p$ & $L_M(p,q)$\\
\midrule
$0$ & $5\leq p\leq10$
& $p^2(p-7)+4p-1$\\
$1$ & $4\leq p\leq10$
& $(p-4)(p^2-p+1)$\\
$2$ & $4\leq p\leq10$
& $p^2(p-7)+4p-13$\\
$3$ & $6\leq p\leq10$
& $p^2(p-5)+13p-25$\\
$4$ & $9\leq p\leq10$
& $p^2(p-7)+12p-57$\\
\bottomrule
\end{tabular}
\end{table}

For $q=1$, the lower bound is positive
except when $p=4$, in which case it is
equal to zero. For $q=3$ and $q=4$, all admissible values of $p$ yield positive lower bounds. For $q=0$ and $q=2$, the lower bounds are positive whenever $p\geq7$. Consequently, all cases in which
$L_M(p,q)\leq0$ are listed in
Table~\ref{tab:exceptional_branches}.

\begin{table}[!h]
\centering
\caption{Admissible configurations for which
$L_M(p,q)\leq0$.}
\label{tab:exceptional_branches}
\begin{tabular}{ccccc}
\toprule
$n$ & $p$ & $q$ & $M$ & $L_M(p,q)$\\
\midrule
$11$ & $4$ & $1$ & $5$ & $0$\\
$12$ & $4$ & $2$ & $6$ & $-45$\\
$12$ & $5$ & $0$ & $6$ & $-31$\\
$14$ & $5$ & $2$ & $7$ & $-43$\\
$14$ & $6$ & $0$ & $7$ & $-13$\\
$16$ & $6$ & $2$ & $8$ & $-25$\\
\bottomrule
\end{tabular}
\end{table}

Suppose first that $n\in\{12,14,16\}$. If $b=M=n/2$, then Equation~\eqref{eq:bound_M} and
Table~\ref{tab:exceptional_branches}
imply that $\sigma(R)\geq-45$. If $b<M$, then $M-b\geq1$. Since $W\geq100$, it follows from
Equation~\eqref{eq:bound_M} that $\sigma(R)\geq-45+W\geq55>45$.

Now suppose that $n\notin\{12,14,16\}$.
The lower bound is strictly positive
except when $(p,q)=(4,1)$. In this exceptional case, we have $n=11$, $t=0$, and $a=b=M=5$. Thus, $v$ is the root of $R$, and $R$ consists of $v$, its unique child $u$, and three leaves adjacent to $u$. For this configuration, the selected pairs considered in Equation~\eqref{eq:count}
account for all contributions to $P(R)$.
Therefore, the inequality becomes an equality
and $\sigma(R)=0$.

Finally, since every application of the
structural transformation strictly decreases
$\sigma(R)$, equality can occur only if
the original branch already has this
configuration. This completes the proof.
\end{proof}
\endgroup

\begin{figure}[!h]
\centering
\begin{tikzpicture}[
    x=.70cm,y=.70cm,
    edge/.style={draw=black,line width=.55pt},
    vertex/.style={
        circle,draw=black,fill=black,inner sep=1.5pt
    },
    moved/.style={vertex,fill=white},
    centroid/.style={
        circle,draw=black,fill=white,
        inner sep=2.2pt,line width=.8pt
    },
    branch/.style={
        draw=black,dashed,rounded corners=5pt,
        line width=.5pt
    },
    font=\small
]

\begin{scope}
    \draw[branch]
        (-1.95,-2.05) rectangle (1.95,.9);
    \draw[edge] (0,1.5)--(0,.5)--(0,-.6);

    \foreach \j in {-1.5,-.5,.5,1.5}
        \draw[edge] (0,-.6)--(\j,-1.7)
        node[moved]{};
    \node[centroid,label=right:$c$] at (0,1.5){};
    \node[vertex,label=right:$v$] at (0,.5){};
    \node[vertex,label=right:$u$] at (0,-.6){};
    \node at (0,-2.45) {$R: P(R)=569$};
    \node at (0,-2.95) {$\sigma(R)=-31$};

\end{scope}

\draw[->,line width=.8pt]
    (2.2,-.5)--(3.8,-.5);

\begin{scope}[shift={(6,0)}]
    \draw[branch]
        (-1.95,-2.05) rectangle (1.95,.9);
    \draw[edge] (0,1.5)--(0,.5)--(0,-1.2);

    \foreach \j in {-1.5,-.75,.75,1.5}
        \draw[edge] (0,.5)--(\j,-1.2)
        node[moved]{};
    \node[centroid,label=right:$c$] at (0,1.5){};
    \node[vertex,label=right:$v$] at (0,.5){};
    \node[vertex,label=below:$u$] at (0,-1.2){};
    \node at (0,-2.45) {$R': P(R')=625$};
    \node at (0,-2.95) {$\sigma(R')=25$};

\end{scope}

\end{tikzpicture}

\caption{An example for $n=12$, $b=6$, $p=5$,
and $q=t=0$, in which the structural
transformation increases $P(R)$.
The open circles inside the dashed contours
denote the transferred pendent vertices.
Only the centroid and the considered branch
are shown.}
\label{fig:branch_deficit}
\end{figure}
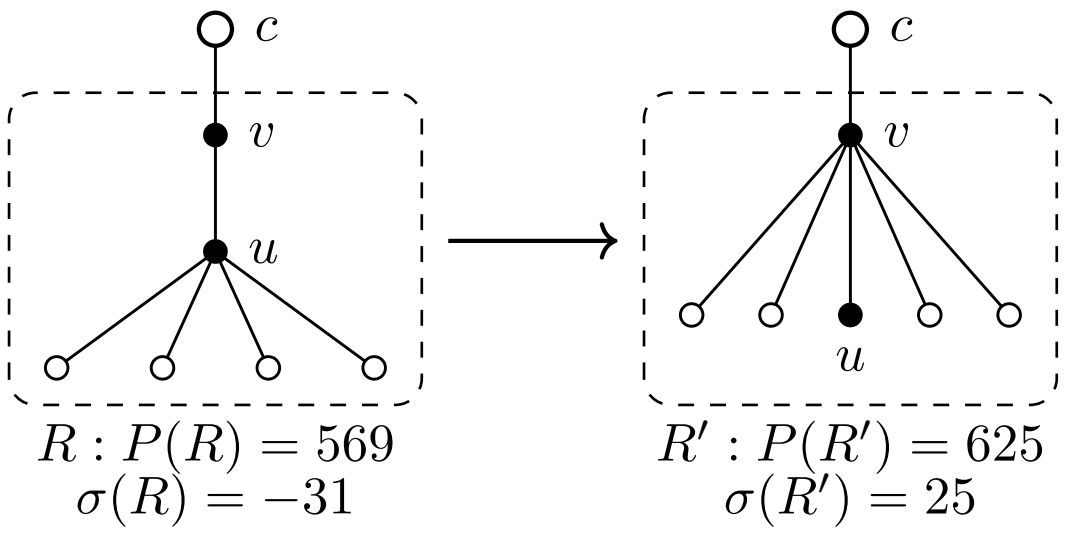

\begin{remark}
The reduction in Lemma~\ref{lem:move} need not decrease $P(R)$.
In Figure~\ref{fig:branch_deficit}, $n=12$ and $R$ consists of
the root $v$, its unique child $u$ and four leaves adjacent to $u$.
Here $b=6$, $p=5$, $q=t=0$ and $bW=600$.
Counting the selected pairs gives
$P(R)=4\cdot100+4\cdot6^2+5\cdot2^2+5\cdot1^2=569$.
Moving the four leaves to $v$ gives $P(R')=625$.
Thus $\sigma(R)=-31<25=\sigma(R')$, illustrating the need for
direct estimates when the sufficient condition fails.
\end{remark}

\subsection{Proof of the main theorem}
\label{sec:main_proof}

We are now in a position to prove
Theorem~\ref{thm:main_result} by combining
the lower bounds for the selected contributions
of rooted branches with the contributions of
pairs formed by their roots.

\begin{proof}[Proof of Theorem~\ref{thm:main_result}]
By Equation~\eqref{eq:star_index},
$NT(S_n)=(n-1)(n-2)^2$. Suppose that $T\in\mathcal{T}(n)$, with $n\geq11$, is not isomorphic to $S_n$.
Root $T$ at a centroid $c$, and let
$R_1,\ldots,R_d$ be its branches at $c$,
with orders $b_1,\ldots,b_d$, respectively.
Since $T$ is not a star, at least one branch
has order at least two. By Equations~\eqref{eq:global_branch_difference}
and~\eqref{eq:branch_difference}, we obtain
\begin{equation}
\label{eq:finish}
NT(T)-NT(S_n)\geq
\sum_{i=1}^{d}\sigma(R_i)
+\sum_{1\leq i<j\leq d}(b_i-b_j)^2.
\end{equation}

We distinguish three cases.

\medskip
\noindent
\textbf{Case 1. $n\notin\{11,12,14,16\}$.}
By Lemma~\ref{lem:stop}, every branch of order
at least two has positive excess, whereas
every branch of order one has zero excess.
Since $T$ is not a star, we obtain
\[
\sum_{i=1}^{d}\sigma(R_i)>0.
\]
Consequently, Equation~\eqref{eq:finish} yields
$NT(T)>NT(S_n)$.

\medskip
\noindent
\textbf{Case 2. $n\in\{12,14,16\}$.}
Suppose first that $b_i<n/2$ for every $i$.
By Lemma~\ref{lem:stop}, each branch of order
at least two has excess greater than $45$,
while every singleton branch has zero excess.
Thus,
\[
\sum_{i=1}^{d}\sigma(R_i)>0,
\]
and hence $NT(T)>NT(S_n)$. Suppose now that there exists a branch $R_k$ of order $b_k=n/2$. Since
$\sum_{i=1}^{d}b_i=n-1$, such a branch is unique.

By Lemma~\ref{lem:stop}, $\sigma(R_k)\geq-45$.
If another branch $R_j$ has order at least two,
then $\sigma(R_j)>45$.
Since all remaining branches have non-negative
excess, we obtain
\[
\sum_{i=1}^{d}\sigma(R_i)
\geq\sigma(R_k)+\sigma(R_j)>0.
\]

Otherwise, all remaining branches have order
one, and there are exactly $n/2-1$ such branches.
Consequently,
\[
\sum_{1\leq i<j\leq d}(b_i-b_j)^2
=\left(\frac n2-1\right)^3.
\]
By Equation~\eqref{eq:finish}, we obtain
\[
\begin{aligned}
NT(T)-NT(S_n)
&\geq-45+\left(\frac n2-1\right)^3\geq-45+125=80>0.
\end{aligned}
\]
Thus, $NT(T)>NT(S_n)$ in all configurations
for $n\in\{12,14,16\}$.

\medskip
\noindent
\textbf{Case 3. $n=11$.}
By Lemma~\ref{lem:stop}, both sums on the
right-hand side of Equation~\eqref{eq:finish}
are non-negative.
If at least one is positive, then
$NT(T)>NT(S_n)$. Suppose that both sums vanish, that is,
\[
\sum_{i=1}^{d}\sigma(R_i)=0
\quad\text{and}\quad
\sum_{1\leq i<j\leq d}(b_i-b_j)^2=0.
\]
The second equality implies that all branches
have the same order, which is at least two
since $T$ is not a star.

By the equality condition in Lemma~\ref{lem:stop}, each branch has order five and consists of its root, its unique child, and three leaves adjacent to that child.
Since $\sum_{i=1}^{d}b_i=10$, there are exactly
two such branches. Consequently,
$T\cong D(3,5,3)$, as illustrated in
Figure~\ref{fig:sharpness}(a).

Let $x$ be a pendent vertex attached to one endpoint of the underlying path $P_5$, and let $v_5$ be its opposite endpoint. Since $d(x,v_5)=5$, removing the middle edge of $P_{xv_5}$ yields components of orders five and six. By Lemma~\ref{lem:distance_decomposition}, $\eta_T(x,v_5)^2=1$. Moreover, both $x$ and $v_5$ lie at distance at least two from $c$ and belong to distinct branches. Thus $\{x,v_5\}$ belongs to none of the sets $\mathcal P(R_i)$ and is not a pair of branch roots.

By symmetry, there are six distinct pairs of this type, each contributing one and none counted in Equation~\eqref{eq:whole}. Adding these contributions to Equation~\eqref{eq:finish} gives
\[
NT(T)-NT(S_{11})\geq\sum_{i=1}^{d}\sigma(R_i)+\sum_{1\leq i<j\leq d}(b_i-b_j)^2+6=6>0.
\]

Hence, in all three cases, $NT(T)>NT(S_n)$
whenever $T\not\cong S_n$, proving that $S_n$
is the unique minimizer up to isomorphism.
\end{proof}

\begin{remark}
The condition $n\geq11$ in
Theorem~\ref{thm:main_result} is sharp.
Consider the double broom $D(3,4,3)$ of order
ten, as in Furtula~\cite{Furtula2022} and
illustrated in Figure~\ref{fig:sharpness}(b).

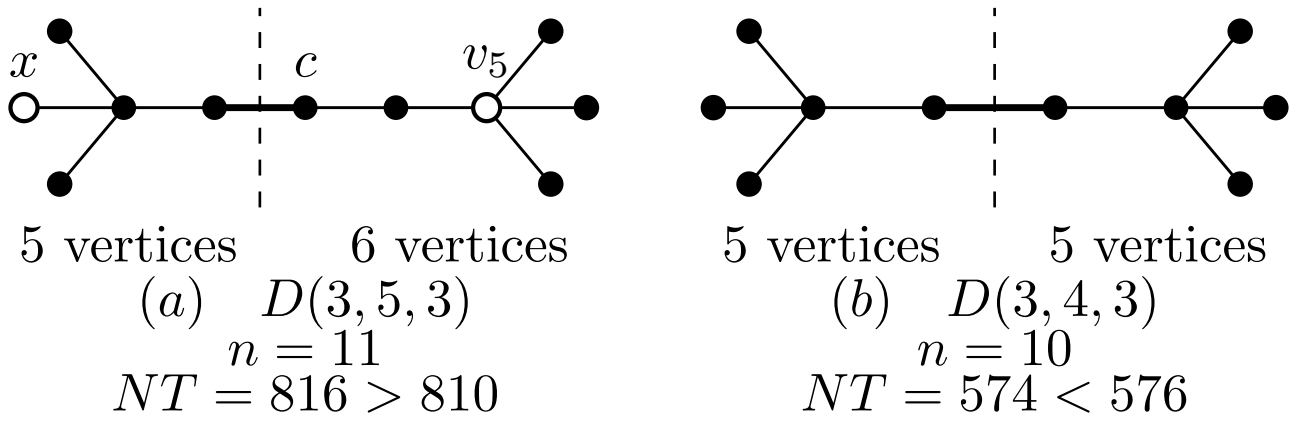
\begin{figure}[!h]
\centering
\begin{tikzpicture}[
    x=.60cm,y=.60cm,
    edge/.style={draw=black,line width=.55pt},
    vertex/.style={
        circle,draw=black,fill=black,inner sep=1.5pt
    },
    endpoint/.style={
        circle,draw=black,fill=white,
        inner sep=1.8pt,line width=.8pt
    },
    middle/.style={draw=black,line width=1.3pt},
    cut/.style={draw=black,dashed,line width=.5pt},
    font=\small
]

\begin{scope}
    \draw[edge] (0,0)--(4,0);
    \foreach \ang in {130,180,230}
        \draw[edge] (0,0)--++(\ang:1.1)
        node[vertex]{};

    \foreach \ang in {-50,0,50}
        \draw[edge] (4,0)--++(\ang:1.1)
        node[vertex]{};
    \draw[middle] (1,0)--(2,0);
    \draw[cut] (1.5,-1.1)--(1.5,1.1);
    \foreach \i in {0,...,4}
        \node[vertex] at (\i,0){};
    \node[endpoint] at (-1.1,0){};
    \node[endpoint] at (4,0){};

    \node[above=2pt] at (-1.1,0) {$x$};
    \node[above=2pt] at (2,0) {$c$};
    \node[above=2pt] at (4,0) {$v_5$};
    \node at (.05,-1.5) {$5$ vertices};
    \node at (3.7,-1.5) {$6$ vertices};
    \node at (2,-2.15) {$(a)\quad D(3,5,3)$};
    \node at (2,-2.65) {$n=11$};
    \node at (2,-3.15) {$NT=816>810$};

\end{scope}

\begin{scope}[shift={(7.6,0)}]
    \draw[edge] (0,0)--(4,0);
    \foreach \ang in {130,180,230}
        \draw[edge] (0,0)--++(\ang:1.1)
        node[vertex]{};

    \foreach \ang in {-50,0,50}
        \draw[edge] (4,0)--++(\ang:1.1)
        node[vertex]{};
    \draw[middle] ({4/3},0)--({8/3},0);
    \draw[cut] (2,-1.1)--(2,1.1);
    \foreach \i in {0,...,3}
        \node[vertex] at ({4*\i/3},0){};
    \node at (.2,-1.5) {$5$ vertices};
    \node at (3.8,-1.5) {$5$ vertices};
    \node at (2,-2.15) {$(b)\quad D(3,4,3)$};
    \node at (2,-2.65) {$n=10$};
    \node at (2,-3.15) {$NT=574<576$};

\end{scope}

\end{tikzpicture}
\caption{Double brooms of orders eleven and ten.
In (a), the open circles identify the pair
$\{x,v_5\}$, whose contribution is not counted
in the lower bound of Equation~\eqref{eq:whole}.
In (b), the double broom $D(3,4,3)$ has a smaller
Trinajsti\'c index than $S_{10}$.
The dashed lines indicate the separation induced
by the highlighted middle edges.}
\label{fig:sharpness}
\end{figure}

By Lemma~\ref{lem:distance_decomposition},
the six pendent edges contribute $6\cdot64$,
while the pairs of vertices of the underlying
path contribute $2\cdot2^2+2\cdot1^2=10$.
Each pendent vertex paired with the other
three path vertices contributes
$5^2+2^2+1^2=30$.

Pairs of pendent vertices contribute zero,
since they either have a common neighbor
or their middle edge separates the tree
into two components of equal order.
Consequently, $NT(D(3,4,3))=384+10+180=574<576=NT(S_{10})$. Thus, the condition $n\geq11$ cannot be weakened.
\end{remark}

For $3\leq n\leq10$, we generated trees recursively, starting with $P_2$, by attaching one new leaf to each vertex of each representative of order $n-1$ and retaining exactly one representative per isomorphism class. This procedure is exhaustive: every tree of order $n$ has a leaf whose deletion yields a tree of order $n-1$, which is represented at the preceding step. For each representative, the index was evaluated directly from Equation~\eqref{eq:trinajstic}. Table~\ref{tab:small_order_trees} reports the number of isomorphism classes, the minimum value, and the corresponding minimizer at each order.

\begin{table}[!h]
\centering
\caption{Number of non-isomorphic trees and minimizers of the Trinajsti\'c index for $3\leq n\leq10$.}
\label{tab:small_order_trees}
\small
\begin{tabular}{cccc}
\toprule
$n$ & Number of trees & Minimizer & Minimum $NT$ \\
\midrule
$3$ & $1$ & $P_3$ & $2$ \\
$4$ & $2$ & $P_4$ & $10$ \\
$5$ & $3$ & $P_5$ & $30$ \\
$6$ & $6$ & $P_6$ & $70$ \\
$7$ & $11$ & $P_7$ & $140$ \\
$8$ & $23$ & $D(2,4,2)$ & $238$ \\
$9$ & $47$ & $D(2,5,2)$ & $382$ \\
$10$ & $106$ & $D(3,4,3)$ & $574$ \\
\bottomrule
\end{tabular}
\end{table}

The minimizer is unique up to isomorphism at each of these orders. For $6\leq n\leq10$, the minimizing trees agree with those depicted in Figure~4 of Furtula \cite{Furtula2022}. Together with Theorem~\ref{thm:main_result}, this completes the characterization of the minimizers for every $n\geq3$.

\subsection{Extremal results for the general Trinajsti\'c index}
\label{sec:general_index}

Theorem~\ref{thm:main_result} also yields an extremal result for the general Trinajsti\'c index introduced in \cite{Wang2022}. For every tree $T$ of order $n\geq3$ and every pair of distinct vertices $u,v\in V(T)$, we have $1\leq n(u),n(v)$ and $n(u)+n(v)\leq n$. Consequently, $|\eta_T(u,v)|\leq n-2$. Moreover, for every $\alpha>0$,
\begin{equation}
\label{eq:general_star_index}
NT_\alpha(S_n)=(n-1)(n-2)^\alpha,
\end{equation}
since the $n-1$ pendent edges are the only pairs with nonzero contributions.

\begin{corollary}
Let $T\in\mathcal{T}(n)$, where $n\geq11$, and let $0<\alpha\leq2$. Then
\[
NT_\alpha(T)\geq(n-1)(n-2)^\alpha,
\]
with equality if and only if $T\cong S_n$.
\end{corollary}

\begin{proof}
For $0\leq x\leq n-2$ and $0<\alpha\leq2$, we have
\[
x^\alpha\geq(n-2)^{\alpha-2}x^2.
\]
Indeed, the inequality is immediate for $x=0$, whereas for $x>0$ it follows from $x^{\alpha-2}\geq(n-2)^{\alpha-2}$. Applying this inequality to $x=|\eta_T(u,v)|$ and summing over all unordered pairs of distinct vertices, we obtain
\[
\begin{aligned}
NT_\alpha(T)&\geq(n-2)^{\alpha-2}NT(T)\geq(n-1)(n-2)^\alpha,
\end{aligned}
\]
where the second inequality follows from Theorem~\ref{thm:main_result}. If $T\not\cong S_n$, then the second inequality is strict. Conversely, Equation~\eqref{eq:general_star_index} shows that equality holds for $S_n$.
\end{proof}

\subsection{Critical exponents for star minimization}
\label{sec:critical_exponents}

We now determine how the extremal role of the star changes as the exponent $\alpha$ varies. For a tree $T$ of order $n\geq3$, define the normalized index
\begin{equation}
\label{eq:normalized_general_index}
F_T(\alpha)=\frac{NT_\alpha(T)}{(n-2)^\alpha}=\sum_{\{u,v\}\in\binom{V(T)}{2}}\left(\frac{|\eta_T(u,v)|}{n-2}\right)^\alpha,\qquad \alpha>0.
\end{equation}
By Equation~\eqref{eq:general_star_index}, $F_{S_n}(\alpha)=n-1$ for every $\alpha>0$. Let $\ell(T)$ denote the number of leaves of $T$.

\begin{lemma}
\label{lem:normalized_index}
Let $T$ be a tree of order $n\geq4$ such that $T\not\cong S_n$. Then $F_T$ is continuous and strictly decreasing on $(0,\infty)$, and
\[
\lim_{\alpha\to\infty}F_T(\alpha)=\ell(T)<n-1.
\]
\end{lemma}

\begin{proof}
Since $0\leq|\eta_T(u,v)|/(n-2)\leq1$, each summand in Equation~\eqref{eq:normalized_general_index} is continuous and non-increasing as a function of $\alpha>0$. To establish strict monotonicity, consider a diametral path $v_0v_1\cdots v_D$ of $T$. Since $T$ is not a star, $D\geq3$. The vertex $v_0$ is a leaf, and the component of $T-v_1$ containing $v_2$ has order $k$ with $2\leq k\leq n-2$, since it contains $v_2$ and $v_3$ and contains neither $v_0$ nor $v_1$. By Lemma~\ref{lem:distance_decomposition}, applied to $\{v_0,v_2\}$, we have $n(v_0)=1$ and $n(v_2)=k$. Hence
\[
0<|\eta_T(v_0,v_2)|=k-1<n-2.
\]
The corresponding summand is strictly decreasing, and thus so is $F_T$.

As $\alpha\to\infty$, a summand tends to zero if $|\eta_T(u,v)|<n-2$ and equals one if $|\eta_T(u,v)|=n-2$. We claim that the latter equality holds precisely when $uv$ is a pendent edge. Indeed, it requires the two vertex counts to be $1$ and $n-1$, so no vertex is equidistant from $u$ and $v$. By Lemma~\ref{lem:distance_decomposition}, their distance must be odd and the middle edge of $P_{uv}$ must separate a singleton component from the rest of the tree. The singleton endpoint is a leaf. Since the middle edge of a path of length at least three has at least two path vertices on each side, we must have $d(u,v)=1$. Conversely, every pendent edge has absolute difference $n-2$.

There are exactly $\ell(T)$ pendent edges, since $n\geq4$. The limit therefore equals $\ell(T)$, which is at most $n-2$ because $T$ is not a star.
\end{proof}

\begin{theorem}
\label{thm:critical_exponent}
For every integer $n\geq4$, there exists a unique real number $\alpha_n>0$ such that the following statements hold.
\begin{enumerate}
\item[(i)] If $0<\alpha<\alpha_n$, then $S_n$ is the unique minimizer of $NT_\alpha$ over $\mathcal{T}(n)$, up to isomorphism.
\item[(ii)] If $\alpha=\alpha_n$, then $S_n$ and at least one non-star tree attain the minimum of $NT_\alpha$ over $\mathcal{T}(n)$.
\item[(iii)] If $\alpha>\alpha_n$, then $S_n$ does not attain the minimum of $NT_\alpha$ over $\mathcal{T}(n)$.
\end{enumerate}
Moreover,
\begin{equation}
\label{eq:critical_exponent_ranges}
\begin{cases}
\alpha_n=1, & n=4,\\
1<\alpha_n<2, & 5\leq n\leq10,\\
\alpha_n>2, & n\geq11.
\end{cases}
\end{equation}
\end{theorem}

\begin{proof}
By Theorem~1 of Kramer and Rautenbach \cite{KramerRautenbach2021}, every tree $T$ of order $n\geq4$ satisfies $NT_1(T)\geq(n-1)(n-2)$, with equality if and only if $T\cong S_n$ or $T\cong P_4$. In particular, $F_T(1)\geq n-1$ for every non-star tree, with strict inequality whenever $n\geq5$.

By Lemma~\ref{lem:normalized_index}, $F_T$ is continuous and strictly decreasing and has limit strictly smaller than $n-1$. 
Therefore, for every non-star tree $T$, there exists a unique $\alpha(T)\geq1$ satisfying $F_T(\alpha(T))=n-1$.
Furthermore, $F_T(\alpha)>n-1$ for $0<\alpha<\alpha(T)$, whereas $F_T(\alpha)<n-1$ for $\alpha>\alpha(T)$.

Since $n\geq4$, there is at least one non-star tree of order $n$. There are only finitely many such trees up to isomorphism. Thus, the minimum
\begin{equation}
\label{eq:critical_exponent_definition}
\alpha_n=\min_{\substack{T\in\mathcal{T}(n)\\T\not\cong S_n}}\alpha(T)
\end{equation}
exists and is attained by at least one non-star tree. For $0<\alpha<\alpha_n$, we have $F_T(\alpha)>n-1=F_{S_n}(\alpha)$ for every non-star tree. For $\alpha=\alpha_n$, all non-star trees satisfy $F_T(\alpha_n)\geq n-1$, and equality holds for any tree attaining the minimum in Equation~\eqref{eq:critical_exponent_definition}. For $\alpha>\alpha_n$, such a tree has $F_T(\alpha)<n-1$. Multiplication by the positive factor $(n-2)^\alpha$ proves (i)--(iii). These properties also establish the uniqueness of $\alpha_n$.

It remains to establish Equation~\eqref{eq:critical_exponent_ranges}. For $n=4$, the only non-star tree up to isomorphism is $P_4$, and the equality condition of Kramer and Rautenbach gives $F_{P_4}(1)=3$. Hence $\alpha_4=1$.

For $n\geq5$, we have $F_T(1)>n-1$ for every non-star tree, and hence $\alpha(T)>1$. Since the minimum in Equation~\eqref{eq:critical_exponent_definition} is attained, $\alpha_n>1$. If $5\leq n\leq10$, Table~\ref{tab:small_order_trees} exhibits a non-star tree $T$ with $NT_2(T)<NT_2(S_n)$. Thus $F_T(2)<n-1$, implying $\alpha_n\leq\alpha(T)<2$. Finally, if $n\geq11$, Theorem~\ref{thm:main_result} gives $F_T(2)>n-1$ for every non-star tree. Therefore $\alpha(T)>2$ for every such tree, and $\alpha_n>2$.
\end{proof}

For $n=3$, the only tree up to isomorphism is $P_3\cong S_3$, which minimizes $NT_\alpha$ for every $\alpha>0$. For $n\geq4$, Theorem~\ref{thm:critical_exponent} characterizes the set of exponents for which the star is a minimizer. By considering a suitable family of balanced double brooms, we now establish an asymptotic upper bound for the critical exponents $\alpha_n$.

\begin{proposition}
\label{prop:critical_exponent_upper_bound}
The critical exponents $\alpha_n$ satisfy
\[
\limsup_{n\to\infty}
\frac{\alpha_n}{\sqrt{\log_2 n}}\leq1.
\]
In particular, $\alpha_n=O(\sqrt{\log n})$.
\end{proposition}

\begin{proof} 
Consider the balanced double broom $T=D(a,k,a)$ of order
$n=2a+k$, where $a\geq1$ and $k\geq2$.
By Lemma~\ref{lem:distance_decomposition},
the $2a$ pendent edges contribute $2a$ to $F_T(\alpha)$.
There are $2a$ pairs consisting of a pendent vertex
and a vertex of the underlying path at distance two,
each with absolute difference $a+k-2$.
Pairs of pendent vertices contribute zero, since they either have a common neighbor or are interchanged by an automorphism of $T$. For every remaining pair, the midpoint is either an internal vertex or the midpoint of an edge of the underlying path. Thus, each of the two endpoint components contains exactly $a$ pendent vertices, implying that their orders differ by at most $k$. Since each remaining pair contains at least one vertex of the underlying path, there are at most $nk$ such pairs. 
Consequently,
\[
F_T(\alpha)\leq
2a+2a\left(\frac{a+k-2}{n-2}\right)^\alpha
+nk\left(\frac{k}{n-2}\right)^\alpha.
\]

Fix $\varepsilon>0$, set $L=\log_2 n$ and
$\alpha=(1+\varepsilon)\sqrt L$, and choose an integer
$k$ of the same parity as $n$ such that
\[
k=n2^{-\sqrt L}+O(1).
\]
Setting $a=(n-k)/2$, we obtain, as $n\to\infty$,
\[
\begin{aligned}
\frac{2a}{k-1}
\left(\frac{a+k-2}{n-2}\right)^\alpha
&=2^{-\varepsilon\sqrt L+o(1)}\to0,\\
\frac{nk}{k-1}
\left(\frac{k}{n-2}\right)^\alpha
&=2^{-\varepsilon L+o(\sqrt L)}\to0.
\end{aligned}
\]
Hence, for all sufficiently large $n$,
\[
F_T(\alpha)<2a+k-1=n-1.
\]
By Theorem~\ref{thm:critical_exponent},
we have $\alpha_n<(1+\varepsilon)\sqrt{\log_2 n}$.
Since $\varepsilon>0$ is arbitrary, the desired
upper bound follows.
\end{proof}

Determining the exact values of $\alpha_n$ for $n\geq5$, establishing their asymptotic order of growth, and characterizing the non-star minimizers at and beyond the critical exponent remain natural directions for further research.

\section{Conclusion}
\label{sec:conclusion}

We have constructed two infinite families of counterexamples to Theorem~2.1 of Wang et al. \cite{Wang2024}, which invalidate the argument used in their proof of Furtula's conjecture. Our independent proof relies on lower bounds for selected pair contributions within branches rooted at a centroid, rather than on a monotonicity property of the entire Trinajsti\'c index. This distinction is essential to overcoming the obstruction exhibited by the counterexamples.

We have established that the star uniquely minimizes the Trinajsti\'c index among trees of order $n\geq11$, attaining the minimum value $(n-1)(n-2)^2$. Exhaustive enumeration completes the characterization of the minimizers: paths for $3\leq n\leq7$ and balanced double brooms for $8\leq n\leq10$, each unique up to isomorphism. In particular, the threshold $n\geq11$ is sharp. Furthermore, the extremal result extends to the general Trinajsti\'c index for every $n\geq11$ and $0<\alpha\leq2$.

For each order $n\geq4$, we have also established the existence of a unique critical exponent $\alpha_n$ determining the extremal behavior of the star. Specifically, the star is the unique minimizer for $0<\alpha<\alpha_n$, shares the minimum with at least one non-star tree at $\alpha=\alpha_n$, and ceases to be a minimizer for $\alpha>\alpha_n$. The relations $\alpha_4=1$, $1<\alpha_n<2$ for $5\leq n\leq10$, and $\alpha_n>2$ for $n\geq11$ connect the extremal result of Kramer and Rautenbach \cite{KramerRautenbach2021} with Furtula's conjecture through the general Trinajsti\'c index. Moreover, by considering a suitable family of balanced double brooms, we have established the asymptotic upper bound $\limsup_{n\to\infty}\alpha_n/\sqrt{\log_2 n}\leq1$, which implies that $\alpha_n=O(\sqrt{\log n})$. Natural directions for further research include determining the exact values of $\alpha_n$, establishing their asymptotic order of growth, and characterizing the minimizing trees at and beyond the critical exponent.

\subsubsection*{Acknowledgement}
This work was partially supported by the Coordenação de Aperfeiçoamento de Pessoal de Nível Superior – Brasil (CAPES) – Finance Code 001; the Conselho Nacional de Desenvolvimento Científico e Tecnológico (CNPq) 317900/2025-0; 409288/2024-1; and the Fundação Carlos Chagas Filho de Amparo à Pesquisa do Estado do Rio de Janeiro (FAPERJ) Processo SEI-260003/014835/2023, E-26/210.649/2023.

\subsubsection*{Declaration of generative AI and AI-assisted technologies in the manuscript preparation process}
During the preparation of this manuscript, the authors used ChatGPT (OpenAI) to assist with writing, language revision, and consistency checks. The authors reviewed and edited the AI-assisted content and take full responsibility for the content of the manuscript.



\begin{thebibliography}{99}

\bibitem{DurantWagner2019}
K. Durant, S. Wagner,
On the centroid of increasing trees,
\textit{Discrete Math. Theor. Comput. Sci.}
\textbf{21} (2019) \#8.

\bibitem{Furtula2022}
B. Furtula,
Trinajsti\'c index,
\textit{Discrete Math. Lett.}
\textbf{9} (2022) 100--106.

\bibitem{Gutman1986}
I. Gutman, O. E. Polansky,
\textit{Mathematical Concepts in Organic Chemistry},
Springer, Berlin, 1986.

\bibitem{KramerRautenbach2021}
M. Kramer, D. Rautenbach,
Minimum distance-unbalancedness of trees,
\textit{J. Math. Chem.}
\textbf{59} (2021) 942--950.

\bibitem{MiklavicSparl2021}
\v{S}. Miklavi\v{c}, P. \v{S}parl,
Distance-unbalancedness of graphs,
\textit{Appl. Math. Comput.}
\textbf{405} (2021) 126233.

\bibitem{SzekelyWang2005}
L. A. Sz\'ekely, H. Wang,
On subtrees of trees,
\textit{Adv. Appl. Math.}
\textbf{34} (2005) 138--155.

\bibitem{Tang2023}
L. Tang,
Extremal bounds on peripherality measures,
\textit{Discrete Math. Lett.}
\textbf{12} (2023) 201--208.

\bibitem{Todeschini2009}
R. Todeschini, V. Consonni,
\textit{Molecular Descriptors for Chemoinformatics},
2nd ed., Wiley-VCH, Weinheim, 2009.

\bibitem{Nenad1992}
N. Trinajsti\'c,
\textit{Chemical Graph Theory},
2nd ed., CRC Press, Boca Raton, 1992.

\bibitem{Wang2022}
J. Wang, Z. Lin, S. Zhang,
General Trinajsti\'c index,
\textit{Croat. Chem. Acta}
\textbf{95} (2022) 93--99.

\bibitem{Wang2024}
J. Wang, Z. Lin, M. Cai, S. Zhang,
Two conjectures on Trinajsti\'c index,
\textit{Filomat}
\textbf{38} (2024) 7627--7633.

\bibitem{Wiener1947}
H. Wiener,
Structural determination of paraffin boiling points,
\textit{J. Am. Chem. Soc.}
\textbf{69} (1947) 17--20.

\end{thebibliography}
\end{document}